\documentclass[11pt,sort&compress]{elsarticle}
\usepackage{fullpage}
\usepackage{amsmath,amssymb,amsthm,array}
\usepackage{xcolor}
\usepackage{tikz}
\usepackage{algorithm}
\usepackage{algpseudocode}
\usepackage{graphicx}

\usetikzlibrary{fit,backgrounds,calc,positioning,shapes.geometric,arrows.meta}

\definecolor{figblue}{RGB}{0,114,178}
\definecolor{figorange}{RGB}{230,159,0}
\definecolor{figgreen}{RGB}{0,158,115}
\colorlet{figgrey}{black!65}

\pgfdeclarelayer{bg}
\pgfdeclarelayer{blobs}
\pgfdeclarelayer{halo}
\pgfsetlayers{bg,blobs,halo,main}

\tikzset{
  fig/.style={line cap=round, line join=round, label distance=2.5pt, every label/.style={inner sep=1pt}},
  vtxbase/.style={circle, inner sep=0pt, minimum size=5pt},
  vtx/.style={vtxbase, fill=black!75, draw=black!75, line width=0.4pt},
  svtx/.style={vtxbase, fill=figblue, draw=black!80, line width=0.4pt, double=white, double distance=0.7pt},
  mvtx/.style={vtxbase, fill=white, draw=black, line width=0.9pt},
  zvtx/.style={rectangle, inner sep=0pt, minimum size=6pt, fill=figgreen, draw=black, line width=0.6pt},
  edge/.style={draw=figgrey, line width=0.6pt},
  nedge/.style={draw=black!45, line width=0.6pt, dash pattern=on 2.2pt off 1.6pt},
  blob/.style={draw=black!45, fill=black!5, line width=0.5pt, rounded corners=9pt, inner sep=7pt},
  band/.style={draw=black!14, line width=9pt, line cap=butt},
  halo/.style={circle, inner sep=0pt, minimum size=12.5pt, fill=figorange!55},
  haloB/.style={circle, inner sep=0pt, minimum size=12.5pt, fill=figgreen!40},
  setA/.style={draw=figorange!90!black, fill=figorange!18, line width=0.7pt, rounded corners=6pt},
  setB/.style={draw=figgreen!85!black, fill=figgreen!15, line width=0.7pt, rounded corners=6pt, dash pattern=on 3pt off 1.5pt},
  setC/.style={draw=figblue!85!black, fill=figblue!10, line width=0.7pt, rounded corners=6pt},
  note/.style={font=\small, inner sep=1pt},
  tnode/.style={draw=black!60, fill=black!5, rounded corners=3pt, inner sep=2.5pt, font=\small, minimum height=13pt},
  tedge/.style={draw=black!55, line width=0.6pt},
}
\newcommand{\hl}[1]{\begin{pgfonlayer}{halo}\node[halo] at (#1) {};\end{pgfonlayer}}
\newcommand{\hlB}[1]{\begin{pgfonlayer}{halo}\node[haloB] at (#1) {};\end{pgfonlayer}}

\usepackage[colorlinks=true,linkcolor=blue!60!black,citecolor=blue!60!black,urlcolor=blue!60!black]{hyperref}

\newtheorem{theorem}{Theorem}[section]
\newtheorem{lemma}[theorem]{Lemma}
\newtheorem{proposition}[theorem]{Proposition}
\newtheorem{corollary}[theorem]{Corollary}
\theoremstyle{definition}
\newtheorem{definition}[theorem]{Definition}
\newtheorem{example}[theorem]{Example}
\theoremstyle{remark}
\newtheorem{remark}[theorem]{Remark}

\DeclareMathOperator{\adim}{adim}
\DeclareMathOperator{\diam}{diam}
\newcommand{\N}{\mathbb{N}}
\newcommand{\cH}{\mathcal{H}}
\newcommand{\mplus}{m^{+}}
\newcommand{\mminus}{m^{-}}
\newcommand{\symdiff}{\mathbin{\triangle}}
\newcommand{\F}{\mathbb{F}}

\begin{document}
\begin{frontmatter}
\journal{Discrete Applied Mathematics}

\setcounter{page}{1}
\title{The $k$-metric dimension of joins and lexicographic products of graphs}

\author[1,2]{Murad ul Islam Khan}
\ead{muradulislam@uoh.edu.pk}

\cortext[x]{Corresponding Author}
\author[3]{Sakander Hayat\corref{x}}
\ead{sakander1566@gmail.com}

\author[1]{Ghulam Haidar}
\ead{haidersehani012@gmail.com}

%\author[5]{Mohammed J.F. Alenazi}
%\ead{mjalenazi@ksu.edu.sa}

\address[1]{\emph{Department of Mathematics,\\ 
University of Haripur, 22620, Pakistan\vspace*{0.2cm}}}

\address[2]{\emph{Department of Philosophy and Artificial Intelligence,\\ 
Ibn Haldun University, Turkey.\vspace{0.2cm}}}

\address[3]{\emph{Mathematical Sciences, Faculty of Science, \\
Universiti Brunei Darussalam, \\
Jln Tungku Link, Gadong BE1410 Brunei Darussalam.\vspace*{0.2cm}}}

%\address[5]{\emph{Department of Computer Engineering,\\ College of Computer and Information Sciences (CCIS),\\ 
%King Saud University, Riyadh 11451, Saudi Arabia.\vspace{0.2cm}}}

\begin{abstract}
The $k$-metric dimension of a connected graph is the least number of vertices distinguishing every two 
vertices at least $k$ times. We determine it for joins and lexicographic products over connected base graphs 
of order at least two, for every $k$ and arbitrary, possibly trivial or disconnected, factors. Each factor 
enters through a table of least sizes of adjacency generators with prescribed domination of the factor and its 
complement, computable along the modular decomposition. On random graphs with up to 6400 vertices of modular width 
at most six, for $k$ at most three, our algorithm computed all 315 finite values exactly within 45 seconds, 
whereas at 800 vertices two integer programming solvers, under the same time and memory limits, proved fewer than 
half of them (HiGHS ran out of memory on all graphs of that size; CP-SAT proved 15 of the 35 values). A conjecture 
of Estrada-Moreno, Ram\'{\i}rez-Cruz and Rodr\'{\i}guez-Vel\'azquez on joins with a single vertex holds for $k$ at 
most three and fails for every larger $k$, where, for graphs whose join with a vertex has a $k$-adjacency generator, 
we determine up to constant factors how far the $k$-adjacency dimension of the join can exceed that of the graph.
\end{abstract}

\begin{keyword}
$k$-metric dimension\sep fault-tolerant metric dimension\sep graph join\sep lexicographic product\sep modular decomposition\sep exact algorithms\\
\MSC[2020] 05C12\sep 05C76\sep 05C69\sep 05C85
\end{keyword}
\end{frontmatter}

\section{Introduction}\label{sec:intro}

In a connected graph $G$, the \emph{metric dimension} $\dim(G)$ is the minimum size of a set $S\subseteq V(G)$ such that every vertex is determined by its vector of distances to the vertices of $S$. It was introduced independently by Slater~\cite{Slater75} and by Harary and Melter~\cite{HararyMelter76}, recast as the placement of landmarks for navigation by Khuller, Raghavachari and Rosenfeld~\cite{Khuller96}, and developed through resolvability by Chartrand, Eroh, Johnson and Oellermann~\cite{Chartrand00}; Tillquist, Frongillo and Lladser~\cite{Tillquist23survey} and Kuziak and Yero~\cite{Kuziak21survey} survey its theory and applications. To tolerate the failure of up to $k-1$ landmarks, Estrada-Moreno, Rodr\'{\i}guez-Vel\'azquez and Yero~\cite{EMRVY15} defined the \emph{$k$-metric dimension} $\dim_k(G)$, in which every pair of distinct vertices must be distinguished by at least $k$ vertices of $S$; for $k=2$ it is the \emph{fault-tolerant metric dimension} of Hernando, Mora, Slater and Wood~\cite{Hernando08fault}. Replacing the distance by the adjacency distance, which is $0$ on equal vertices, $1$ on adjacent vertices and $2$ otherwise, gives the \emph{$k$-adjacency dimension} $\adim_k(G)$ of Estrada-Moreno, Ram\'{\i}rez-Cruz and Rodr\'{\i}guez-Vel\'azquez~\cite{ERR16}, and the two parameters agree on connected graphs of diameter at most two. The observation behind this paper is that in a join of at least two graphs, or in a lexicographic product over a connected base graph with at least two vertices, every vertex outside a copy of a factor is adjacent to all of that copy or to none of it, and at the same distance from all its vertices, while two distinct vertices of one copy are at distance $1$ or $2$. Inside the factors only adjacency matters, and what counts is how a set of vertices of a factor separates its vertices from outside vertices.\\

Yero, Estrada-Moreno and Rodr\'{\i}guez-Vel\'azquez~\cite{Yero17computing} proved that computing $\dim_k$ is NP-hard, gave a linear-time algorithm for trees, and showed that the largest $k$ for which a graph has a $k$-metric generator can be found in polynomial time. Adar and Epstein~\cite{Adar17kmetric} studied weighted and unweighted versions of $\dim_k$ for paths, complete graphs, complete bipartite graphs and wheels, and Klav\v{z}ar, Rahbarnia and Tavakoli~\cite{Klavzar21binary} gave an integer linear program for $\dim_k$, a closed formula for hierarchical products and lower bounds for splice and link products. On the cost of fault tolerance, Knor, Sedlar and \v{S}krekovski~\cite{Knor25fault} extended the bound of~\cite{Hernando08fault} to $\dim_{k+1}(G)\le\dim_k(G)\bigl(1+2\cdot 5^{\dim_k(G)-1}\bigr)$ for $k\ge2$ and graphs of vertex connectivity at least $k+1$, with exponential growth possible, while Geneson and Tsai~\cite{Geneson26fault} proved $\dim_2(G)\le\dim(G)\bigl(2+3^{\dim(G)-1}\bigr)$~\cite[Theorem~2.7]{Geneson26fault}, showed that the base $3$ cannot be lowered, and studied fault tolerance for variants of metric dimension, the adjacency dimension among them. For structured families, Prabhu, Klav\v{z}ar, Bharani Dharan and Radha~\cite{Prabhu26computing} expressed the fault-tolerant metric dimension of point-attached graphs through their primary subgraphs, Haidar et al.~\cite{Haidar26unified} studied it for layered sequential join graphs, with applications to hierarchical networks, and Asif et al.~\cite{Asif26fault} determined it for bicyclic graphs and leafless cacti, with applications to the resilience of supply chains, after Khan et al.~\cite{Khan23bicyclic} had shown that two families of bicyclic graphs have constant metric dimension.\\

For joins, Estrada-Moreno, Ram\'{\i}rez-Cruz and Rodr\'{\i}guez-Vel\'azquez~\cite{ERR16} determined $\dim_1(G+H)$ and proved the lower bound $\adim_k(G)+\adim_k(H)\le\adim_k(G+H)$ for non-trivial $G$ and $H$, which for $r$ factors follows from~\cite[Theorem~11]{EYR16lex} with the base graph $K_r$. For $k=2$ and connected non-trivial factors, Cabaro and Rara~\cite{CR21} gave formulas for $\dim_2(K_1+G)$ and $\dim_2(G+H)$ in terms of strictly locating numbers; as printed, their definition of a $2$-locating set accepts a vertex as its own witness, and their formula~\cite[Corollary~3]{CR21} then gives at most $6$ for $\dim_2(K_3+P_7)=7$, through the set of size four in $P_7$ of~\cite[Example~6]{CR21}, whereas with this case excluded their numbers are the entries $\adim_2(G;a,0)$ of Definition~\ref{def:margins} and their formulas are the case $k=2$ of Corollary~\ref{cor:pivot}. Haidar, Khan, Ali and Khan~\cite{Haidar25joins} expressed the fault-tolerant metric dimension of the join of two connected graphs through a join fault-tolerant metric dimension of each factor, with applications to multi-swarm drone networks. For particular families, Zhang et al.~\cite{Zhang23constant} gave a closed formula for $\dim_1(P_s+P_t)$, and Luo et al.~\cite{Luo26structure} gave a new proof of the non-bipartite case of the characterisation of the graphs of order $n$ with metric dimension $n-2$, in which joins of complete and edgeless graphs arise. For lexicographic products, Jannesari and Omoomi~\cite{JO12} expressed $\dim_1(G\circ H)$ through $\adim_1(H)$, and Estrada-Moreno, Yero and Rodr\'{\i}guez-Vel\'azquez~\cite{EYR16lex} characterised, for non-trivial factors, when a $k$-metric generator exists and proved that $\dim_k(G\circ\cH)=\sum_{v\in V(G)}\adim_k(H_v)$ when $G$ is connected, twin-free and has at least two vertices; the thesis of Estrada-Moreno~\cite{EM16thesis} shows that their sufficient condition for this equality is also necessary and treats $k=2$ with equal factors case by case. On the algorithmic side, Bonnet and Purohit~\cite{Bonnet21treewidth} proved that metric dimension is $\mathrm{W}[1]$-hard parameterised by treewidth, whereas the modular decomposition~\cite{Gallai67} supports dynamic programming: Epstein, Levin and Woeginger~\cite{ELW15} solved $k=1$ on cographs, Belmonte, Fomin, Golovach and Ramanujan~\cite{BFGR17} solved $k=1$ on graphs of bounded modular width~\cite{Gajarsky13modular}, with trivial modules allowed, and Vietz and Wanke~\cite{VW19} treated $k=2$ on cographs. Thus joins and lexicographic products were treated for $k=1$, at $k=2$ for two connected non-trivial factors, equal non-trivial factors and cographs, and for arbitrary $k$ for non-trivial factors over a connected base graph with at least two vertices, through the twin-free sum formula and its equality criterion.\\

The simplest join, a single vertex joined to a graph $H$, is the subject of a conjecture of Estrada-Moreno, Ram\'{\i}rez-Cruz and Rodr\'{\i}guez-Vel\'azquez~\cite[Conjecture~42]{ERR16} (see also~\cite[Conjecture~3.59]{EM16thesis}): $\adim_k(K_1+H)\le\adim_k(H)+k$ for every non-trivial graph $H$ and every $k\ge1$ for which $K_1+H$ has a $k$-adjacency generator. They proved it for $k\le2$ and under further structural hypotheses, and their computer search over graphs of order at most $11$ and minimum degree two found no counterexample for $k\in\{3,4\}$.
In this paper we show that one table of constrained adjacency dimensions of each factor determines the $k$-metric dimension of joins and lexicographic products for every $k$, and we organise our results around three questions: how $\dim_k$ of a join or a lexicographic product with arbitrary factors is determined by the factors, what follows along the modular decomposition, and how far $\adim_k(K_1+H)$ can exceed $\adim_k(H)$.\\

The answer to the first question is the \emph{$k$-adjacency table} $(\adim_k(H;a,b))_{0\le a,b\le k}$ of a graph $H$ (Definition~\ref{def:margins}), where $\adim_k(H;a,b)$ is the least size of a $k$-adjacency generator of $H$ that is an $a$-tuple dominating set of $\overline{H}$ and a $b$-tuple dominating set of $H$. Our work began with the fault-tolerant metric dimension of joins of several graphs, and Theorem~\ref{thm:join} extends it to every $k$: for $r\ge2$, every $k\ge1$ and arbitrary graphs $G_1,\dots,G_r$, trivial or disconnected ones included, $\dim_k(G_1+\dots+G_r)$ is the minimum of $\sum_{i}\adim_k(G_i;a_i,0)$ over $a\in\{0,\dots,k\}^r$ with $a_i+a_j\ge k$ for $i\ne j$, and Corollary~\ref{cor:pivot} reduces this minimum to a search over one exceptional coordinate. For an arbitrary family $\cH=(H_v)_{v\in V(G)}$, Theorem~\ref{thm:program} expresses $\dim_k(G\circ\cH)$, when $G$ is connected with at least two vertices, and the table of $G\circ\cH$, for every $G$, as optima of integer programs, and Corollary~\ref{thm:reduced} shows that these optima depend only on $G$, $k$ and the tables of the factors; this corollary recovers the known formula for coronas (Remark~\ref{rem:corona}). When every factor is non-trivial, Corollary~\ref{cor:twin} splits $\dim_k(G\circ\cH)$ along the twin classes of $G$, which recovers the formula for $k=1$ (Remark~\ref{rem:k1}), and Remark~\ref{rem:thesis} shows that one equality claimed in~\cite[Theorems~3.95 and~3.96]{EM16thesis} fails.\\

For the second question, the closure of the table gives binary rules for joins and disjoint unions (Corollary~\ref{cor:rules}) and constant tables over prime quotients with non-trivial factors (Proposition~\ref{prop:constant}), while the graphs $K_3$ and $K_{1,3}$ show that neither $\adim_k$ nor the first row of the table suffices for disjoint unions (Remark~\ref{rem:notclosed}). For a connected graph with $n\ge2$ vertices and $k\le n$, evaluation along the modular decomposition computes $\dim_k$ in time polynomial in $n$ for every fixed $k$ and bounded modular width (Remark~\ref{rem:algorithm} and Algorithm~\ref{alg:table}); on cographs it recovers the algorithms of~\cite{ELW15,VW19}, since a connected cograph with at least two vertices has no $k$-metric generator for $k\ge3$. On random graphs built by joins, disjoint unions and lexicographic products with prime quotients of at most six vertices, the algorithm computed all $315$ finite values of $\dim_k$ for $k\le3$ exactly on graphs with up to $6400$ vertices, whereas at $800$ vertices two integer programming solvers, with $300$ seconds and $14$~GB per value, proved fewer than half of the values (Section~\ref{sec:experiments}).\\

For the third question, Theorem~\ref{thm:small} proves the conjectured bound for every $k\le3$, because the table grows by at most one per step in the lower half of its range (Proposition~\ref{prop:step}). For every $k\ge4$, Theorem~\ref{thm:counter} gives graphs $H_{k,r}$, $r\ge k$, with $\adim_k(K_1+H_{k,r})-\adim_k(H_{k,r})\ge r+1$, so the conjecture fails and the difference $\adim_k(K_1+H)-\adim_k(H)$, which we call the \emph{excess} of $H$, is unbounded. Theorem~\ref{thm:growth} determines its order: for $k\ge4$ the largest excess $E_k(s)$ over the graphs $H$ with $\adim_k(H)\le s$ for which $K_1+H$ has a $k$-adjacency generator lies between two positive constant multiples of $s^{\lfloor(k-2)/2\rfloor}$, with constants depending only on $k$, for all $s\ge2(k-2)k$. The upper bound is a packing argument, and the lower bound comes from Reed--Solomon codes. Table~\ref{tab:comparison} sets these results beside what was known before.\\

\begin{table}[ht]
\centering
\small
\renewcommand{\arraystretch}{1.2}
\caption{Our results compared with earlier work.}
\label{tab:comparison}
\begin{tabular}{>{\raggedright\arraybackslash}p{3.4cm}|>{\raggedright\arraybackslash}p{5.5cm}|>{\raggedright\arraybackslash}p{5.3cm}}
\hline
Setting & Known before & This paper \\
\hline
Join $G_1+\dots+G_r$ ($r\ge 2$), any $k\ge 1$, trivial or disconnected factors & $k=1$: $r=2$~\cite[Prop.~45]{ERR16} and cograph/modular-width algorithms~\cite{ELW15,BFGR17}; $k=2$, two connected non-trivial factors~\cite{CR21,Haidar25joins}; lower bound $\sum_i\adim_k(G_i)$ for non-trivial factors, $r=2$~\cite[Thm.~44(i)]{ERR16}, any $r$~\cite[Thm.~11]{EYR16lex} & Exact formula for all $r\ge 2$, $k\ge 1$ and arbitrary factors (Theorem~\ref{thm:join}, Corollary~\ref{cor:pivot}) \\
\hline
Single-vertex join $K_1+H$, any $k\ge 1$ & $k=1$~\cite{JO12}, \cite[Prop.~37]{ERR16}; $k=2$ and $H$ connected~\cite[Cor.~2]{CR21}; a criterion for $\adim_k(K_1+H)=\adim_k(H)$~\cite[Thm.~26]{ERR16} and a condition for $\adim_k(H)+1$~\cite[Prop.~36]{ERR16} & Exact two-term formula for every $H$ and $k\ge 1$ (Corollary~\ref{cor:pivot}) \\
\hline
$G\circ\cH$ ($G$ connected, $|V(G)|\ge 2$), non-trivial factors & Existence~\cite[Thm.~5]{EYR16lex}; $\sum_v\adim_k(H_v)$ when $G$ is twin-free~\cite[Cor.~14(i)]{EYR16lex}, and equality criterion~\cite[Thm.~13]{EYR16lex}, \cite[Thm.~3.72]{EM16thesis}; $k=2$, equal factors case by case~\cite[Thms.~3.82--3.96]{EM16thesis}, \cite{EYR16rel} (with an error in Thms.~3.95--3.96 of~\cite{EM16thesis}) & Twin-class formula for every $k\ge 1$ and arbitrary non-trivial factors (Corollary~\ref{cor:twin}), and counterexample to the complement equality in Thms.~3.95--3.96 (Remark~\ref{rem:thesis}) \\
\hline
$G\circ\cH$ ($G$ connected, $|V(G)|\ge 2$) with trivial factors & $k=1$: algorithm allowing trivial modules~\cite{BFGR17} & Exact integer program and reduced program for every $k\ge 1$ (Theorem~\ref{thm:program}(a), Corollary~\ref{thm:reduced}) \\
\hline
$k$-adjacency table of $G\circ\cH$, any $G$ & $k=1$ states on cographs and bounded modular width~\cite{ELW15,BFGR17}; $k=2$ states on cographs~\cite{VW19} & Closure of the table for every $k\ge 1$ and every quotient (Theorem~\ref{thm:program}(b), Corollary~\ref{thm:reduced}), binary rules (Corollary~\ref{cor:rules}) and bottom-up algorithm (Remark~\ref{rem:algorithm}) \\
\hline
Conjecture~42 of~\cite{ERR16} ($\adim_k(K_1+H)\le\adim_k(H)+k$, when finite) & Proved for $k\le 2$ and under extra structural hypotheses~\cite[Prop.~37, Thm.~38, Prop.~41]{ERR16} & True for $k\le 3$ (Theorem~\ref{thm:small}); false for every $k\ge 4$ with unbounded excess (Theorem~\ref{thm:counter}); exact growth order $s^{\lfloor(k-2)/2\rfloor}$ for $s\ge 2(k-2)k$ (Theorem~\ref{thm:growth}) \\
\hline
\end{tabular}
\end{table}

The rest of the paper is organised as follows. Sections~\ref{sec:prelim} and~\ref{sec:adjtable} recall the notions we use and introduce the $k$-adjacency table; Sections~\ref{sec:joins} to~\ref{sec:single} treat joins, lexicographic products, the modular decomposition and the conjecture on $K_1+H$, and Section~\ref{sec:experiments} compares Algorithm~\ref{alg:table} with general methods before Section~\ref{sec:concl} concludes with open questions.

\section{Preliminaries}\label{sec:prelim}

We recall $k$-metric and $k$-adjacency generators, lexicographic products with a family of factors, twins and modules.

We write $\N=\{0,1,2,\dots\}$. All graphs are finite, simple and have at least one vertex; they need not be connected, and factors of products may be trivial or disconnected. For a graph $G$ we write $V(G)$ and $E(G)$ for its vertex set and edge set, $\Delta(G)$ and $\delta(G)$ for its maximum and minimum degrees, $N_G(x)$ and $N_G[x]=N_G(x)\cup\{x\}$ for the open and closed neighbourhoods of a vertex $x$, and $\deg_G(x)=|N_G(x)|$ for its degree, dropping the subscript $G$ when no ambiguity arises. The path, cycle and complete graph on $n$ vertices are $P_n$, $C_n$ and $K_n$, the star on four vertices is $K_{1,3}$, and the complement of $G$ is $\overline{G}$. We call $K_1$ the trivial graph, and a graph is \emph{non-trivial} if it has at least two vertices.

When $G$ is connected, $d_G(x,y)$ denotes the distance between vertices $x$ and $y$, $\diam(G)$ the diameter of $G$, and for distinct vertices $x,y$
\[
D_G(x,y)=\{z\in V(G):d_G(z,x)\ne d_G(z,y)\}.
\]
For an arbitrary graph $G$, the \emph{adjacency distance} $a_G(z,x)$ is $0$ if $z=x$, $1$ if $zx\in E(G)$, and $2$ otherwise. The vertices that distinguish two distinct vertices $x$ and $y$ by adjacency form the set
\[
C_G(x,y)=\{z\in V(G):a_G(z,x)\ne a_G(z,y)\}=\{x,y\}\cup\bigl(N_G(x)\symdiff N_G(y)\bigr),
\]
where $\symdiff$ denotes the symmetric difference.

Throughout the paper, $k\ge1$ is an integer unless a statement says otherwise. Following Estrada-Moreno, Rodr\'{\i}guez-Vel\'azquez and Yero~\cite{EMRVY15} and Estrada-Moreno, Ram\'{\i}rez-Cruz and Rodr\'{\i}guez-Vel\'azquez~\cite{ERR16}, a set $S\subseteq V(G)$ is a \emph{$k$-metric generator} of a connected graph $G$ if $|S\cap D_G(x,y)|\ge k$ for all distinct $x,y\in V(G)$, and a \emph{$k$-adjacency generator} of an arbitrary graph $G$ if $|S\cap C_G(x,y)|\ge k$ for all distinct $x,y\in V(G)$. The \emph{$k$-metric dimension} $\dim_k(G)$ and the \emph{$k$-adjacency dimension} $\adim_k(G)$ are the minimum cardinalities of such generators, and a generator of minimum cardinality is a \emph{$k$-metric basis} or a \emph{$k$-adjacency basis}. A minimum over the empty set is $\infty$, and $\infty+x=\infty$; in particular a dimension is $\infty$ when no generator exists, and $\adim_k(K_1)=\dim_k(K_1)=0$ because $K_1$ has no pair of distinct vertices. All inequalities between such minima below are proved by sending feasible sets to feasible sets, so they hold also when the minima are infinite.

If $H$ is connected and $\diam(H)\le2$, then $d_H=a_H$, so $D_H(x,y)=C_H(x,y)$ for all distinct $x,y\in V(H)$ and
\begin{equation}\label{lem:diam2}
\dim_k(H)=\adim_k(H)\qquad\text{for every connected graph $H$ with $\diam(H)\le2$.}
\end{equation}

Following Estrada-Moreno, Yero and Rodr\'{\i}guez-Vel\'azquez~\cite{EYR16lex}, for a graph $G$ and a family $\cH=(H_v)_{v\in V(G)}$ of graphs, the \emph{lexicographic product} $G\circ\cH$ (also called the generalised lexicographic product) has vertex set $\bigcup_{u\in V(G)}\{u\}\times V(H_u)$, and two vertices $(u,x)$ and $(v,y)$ are adjacent if and only if either $uv\in E(G)$, or $u=v$ and $xy\in E(H_u)$. When every factor equals a fixed graph $H$ we write $G\circ H$. For $u\in V(G)$, the set $V_u=\{u\}\times V(H_u)$ is \emph{the copy of $H_u$}. The join $G_1+\dots+G_r$ of graphs $G_1,\dots,G_r$ is the lexicographic product $K_r\circ(G_1,\dots,G_r)$, so that $K_\ell\circ H$ is the join of $\ell$ copies of $H$, and their disjoint union $G_1\cup\dots\cup G_r$ is $\overline{K_r}\circ(G_1,\dots,G_r)$.

Two distinct vertices $u,v$ of $G$ are \emph{twins} if $N_G(u)\setminus\{v\}=N_G(v)\setminus\{u\}$; they are \emph{true twins} if moreover $uv\in E(G)$, equivalently $N_G[u]=N_G[v]$, and \emph{false twins} if $uv\notin E(G)$, equivalently $N_G(u)=N_G(v)$. A vertex with no twin is \emph{twin-free}, and so is a graph in which every vertex is twin-free. The following facts are standard (see~\cite[Lemmas~2.3 and~2.5--2.7]{Hernando10extremal}); we recall the short arguments.

\begin{lemma}\label{lem:twins}
Let $G$ be a connected graph.
\begin{enumerate}
\item[\textup{(a)}] Two distinct vertices $u,v\in V(G)$ satisfy $D_G(u,v)=\{u,v\}$ if and only if they are twins.
\item[\textup{(b)}] True twins are at distance $1$, and false twins at distance $2$.
\item[\textup{(c)}] The relations $N_G[u]=N_G[v]$ and $N_G(u)=N_G(v)$ are equivalence relations on $V(G)$, and no vertex has both a true twin and a false twin. Consequently, $V(G)$ is partitioned into true-twin classes of size at least two, false-twin classes of size at least two, and singletons of twin-free vertices, and any two twins lie in the same class of this partition.
\end{enumerate}
\end{lemma}

\begin{proof}
(a) Always $u,v\in D_G(u,v)$. If $u$ and $v$ are twins, the bijection of $V(G)$ that exchanges $u$ and $v$ and fixes every other vertex preserves adjacency, because $N_G(u)\setminus\{v\}=N_G(v)\setminus\{u\}$; as an automorphism of $G$ it preserves distances, so $d_G(w,u)=d_G(w,v)$ for every $w\notin\{u,v\}$. Conversely, if $D_G(u,v)=\{u,v\}$, then every $w\in N_G(u)\setminus\{v\}$ satisfies $d_G(w,v)=d_G(w,u)=1$, so $N_G(u)\setminus\{v\}\subseteq N_G(v)\setminus\{u\}$, and the reverse inclusion holds by symmetry.

(b) True twins are adjacent, and false twins have the same neighbourhood, which is non-empty because $G$ is connected with at least two vertices.

(c) Equality of neighbourhoods is an equivalence relation. If a vertex $u$ had a true twin $v$ and a false twin $w$, then $v\in N_G(u)=N_G(w)$, so $w\in N_G(v)\subseteq N_G[u]$ and hence $w\in N_G(u)=N_G(w)$, which is impossible; the remaining assertions follow.
\end{proof}

A \emph{module} of a graph $G$ is a non-empty set $M\subseteq V(G)$ such that every vertex outside $M$ is adjacent either to all of $M$ or to none of $M$. The modules $V(G)$ and the singletons are \emph{trivial}, and a graph on at least three vertices is \emph{prime} if all its modules are trivial. The modular decomposition of a graph~\cite{Gallai67}, in which every internal node is the lexicographic product of a \emph{quotient} graph with the graphs of its children, is recalled where it is used.

\section{Adjacency generators with prescribed domination}\label{sec:adjtable}

The formulas known for every $k$ assume non-trivial factors and, over a connected twin-free base graph with at least two vertices, need only the adjacency dimensions of the factors. Trivial factors break this even over such a base graph (Example~\ref{ex:p4trivial}), and the table of a disjoint union, the typical disconnected factor, needs both margins of the table introduced here (Remark~\ref{rem:notclosed}). We therefore record, for every graph, how small a $k$-adjacency generator can be when it must also dominate in a prescribed multiple way, establish the elementary properties of these numbers, and show that they grow by at most one per step in the lower half of their range.

\begin{definition}\label{def:margins}
Let $H$ be a graph and let $a,b$ be integers with $0\le a,b\le k$. We denote by $\adim_k(H;a,b)$ the minimum cardinality of a $k$-adjacency generator $S$ of $H$ such that
\[
|S\setminus N_H(x)|\ge a\quad\text{and}\quad |S\cap N_H[x]|\ge b\qquad\text{for every } x\in V(H),
\]
and we call the array $(\adim_k(H;a,b))_{0\le a,b\le k}$ the \emph{$k$-adjacency table} of $H$.
\end{definition}

\begin{figure}[ht]
\centering
\resizebox{0.5\linewidth}{!}{%
\begin{tikzpicture}[fig]
  \node[svtx, label={below:$x$}] (Lx) at (0.0,0.0) {};
  \node[svtx] (Ln1) at (1.1,0.8) {};
  \node[vtx] (Ln2) at (1.1,-0.8) {};
  \node[vtx] (Ln3) at (-1.1,0.8) {};
  \node[svtx] (Lo1) at (2.2,0.8) {};
  \node[svtx] (Lo2) at (2.2,-0.8) {};
  \node[svtx] (Lo3) at (-2.2,0.8) {};
  \node[vtx] (Lo4) at (-1.1,-0.8) {};
  \node[svtx, label={below:$x$}] (Rx) at (6.4,0.0) {};
  \node[svtx] (Rn1) at (7.5,0.8) {};
  \node[vtx] (Rn2) at (7.5,-0.8) {};
  \node[vtx] (Rn3) at (5.3,0.8) {};
  \node[svtx] (Ro1) at (8.6,0.8) {};
  \node[svtx] (Ro2) at (8.6,-0.8) {};
  \node[svtx] (Ro3) at (4.2,0.8) {};
  \node[vtx] (Ro4) at (5.3,-0.8) {};
  % edges of H (left copy)
  \draw[edge] (Lx) -- (Ln1);
  \draw[edge] (Lx) -- (Ln2);
  \draw[edge] (Lx) -- (Ln3);
  \draw[edge] (Ln1) -- (Ln2);
  \draw[edge] (Ln1) -- (Lo1);
  \draw[edge] (Ln2) -- (Lo2);
  \draw[edge] (Lo1) -- (Lo2);
  \draw[edge] (Ln3) -- (Lo3);
  \draw[edge] (Ln3) -- (Lo4);
  \draw[edge] (Lo3) -- (Lo4);
  % edges of H (right copy)
  \draw[edge] (Rx) -- (Rn1);
  \draw[edge] (Rx) -- (Rn2);
  \draw[edge] (Rx) -- (Rn3);
  \draw[edge] (Rn1) -- (Rn2);
  \draw[edge] (Rn1) -- (Ro1);
  \draw[edge] (Rn2) -- (Ro2);
  \draw[edge] (Ro1) -- (Ro2);
  \draw[edge] (Rn3) -- (Ro3);
  \draw[edge] (Rn3) -- (Ro4);
  \draw[edge] (Ro3) -- (Ro4);
  % S \ N(x) (left) and S cap N[x] (right)
  \hl{Lx}\hl{Lo1}\hl{Lo2}\hl{Lo3}
  \hlB{Rx}\hlB{Rn1}
  \node[note] at (0,-1.55) {$S\setminus N_H(x)$: $4$ vertices};
  \node[note] at (6.4,-1.55) {$S\cap N_H[x]$: $2$ vertices};
\end{tikzpicture}}
\caption{The vertices of a set $S$ (ringed) outside the open neighbourhood of $x$ (left) and in its closed neighbourhood (right).}
\label{fig:margins}
\end{figure}
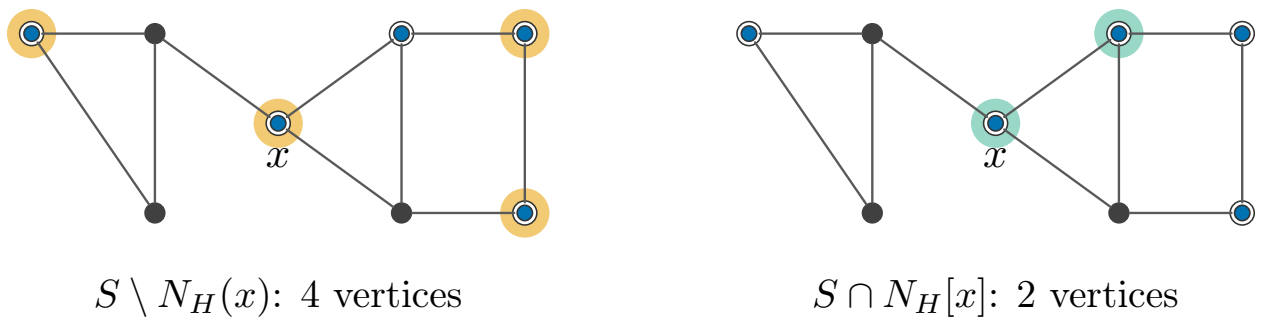

In the language of domination, the second condition says that $S$ is a $b$-tuple dominating set of $H$~\cite{HH00}, and, since $N_{\overline{H}}[x]=V(H)\setminus N_H(x)$, the first says that $S$ is an $a$-tuple dominating set of $\overline{H}$. Both conditions are vacuous at $a=b=0$, so $\adim_k(H;0,0)=\adim_k(H)$, and for $k=1$ the entry $\adim_1(H;0,1)$ is the locating-domination number of $H$ in the sense of Slater~\cite{Sla88}, because a set meets every set $C_H(x,y)$ exactly when the vertices outside it have distinct neighbourhoods in it; by part~(d) of the next lemma, $\adim_1(H;1,0)$ is the locating-domination number of $\overline{H}$. The two conditions measure how well $S$ distinguishes the vertices of $H$ from a new vertex $z$ joined to all of $H$ or to none of it, since for every $x\in V(H)$
\[
C_{K_1+H}(z,x)=\{z\}\cup\bigl(V(H)\setminus N_H(x)\bigr)
\quad\text{and}\quad
C_{K_1\cup H}(z,x)=\{z\}\cup N_H[x]
\]
(Figure~\ref{fig:margins}); in the first identity $x$ itself counts, being at adjacency distance $0$ from $x$ and $1$ from $z$. In a join or a lexicographic product every vertex outside a copy of a factor is of one of these two kinds, which is why the table, and not $\adim_k(H)$ alone, governs these products. In the proofs we use the abbreviations
\[
\mplus_H(S)=\min_{x\in V(H)}|S\setminus N_H(x)|
\qquad\text{and}\qquad
\mminus_H(S)=\min_{x\in V(H)}|S\cap N_H[x]|,
\]
omitting the subscript $H$ when the graph is clear. For $k=1$ the entries with $0\le a,b\le1$ play the role of the states of the algorithms of~\cite{BFGR17} and~\cite{ELW15}, and for $k=2$ the corresponding numbers that of the states of~\cite{VW19} on cographs; the strictly $1$- and $2$-locating numbers of~\cite{CR21} are intended as $\adim_2(H;1,0)$ and $\adim_2(H;2,0)$, while~\cite{EYR16lex} expresses the case of bases through the properties P1--P4.

% fig_margins.tex -- Definition def:margins. The same graph H twice; S = {x, n1, o1, o2, o3}.

\begin{lemma}\label{lem:basic}
Let $H$ be a graph and let $0\le a,b\le k$.
\begin{enumerate}
\item[\textup{(a)}] If $S\subseteq S'\subseteq V(H)$ and $S$ is a $k$-adjacency generator of $H$ \textup{(}a $k$-metric generator, when $H$ is connected\textup{)}, then so is $S'$, and $\mplus_H(S)\le\mplus_H(S')$, $\mminus_H(S)\le\mminus_H(S')$. Moreover, $\adim_k(H;a,b)$ is non-decreasing in $a$ and in $b$.
\item[\textup{(b)}] $\adim_k(H;a,b)<\infty$ if and only if $V(H)$ is a $k$-adjacency generator of $H$ with $\mplus_H(V(H))\ge a$ and $\mminus_H(V(H))\ge b$, where $\mplus_H(V(H))=|V(H)|-\Delta(H)$ and $\mminus_H(V(H))=\delta(H)+1$.
\item[\textup{(c)}] $\adim_k(K_1;a,b)$ is $0$ if $a=b=0$, is $1$ if $\max\{a,b\}=1$, and is $\infty$ if $\max\{a,b\}\ge2$, whereas $\adim_k(H;a,b)\ge k$ if $H$ is non-trivial. In particular, $\adim_k(H)=0$ if and only if $H=K_1$.
\item[\textup{(d)}] $C_{\overline H}(x,y)=C_H(x,y)$ for all distinct $x,y\in V(H)$, $\mplus_{\overline H}(S)=\mminus_H(S)$ and $\mminus_{\overline H}(S)=\mplus_H(S)$ for every $S\subseteq V(H)$, and consequently $\adim_k(\overline H;a,b)=\adim_k(H;b,a)$. Moreover, $\overline{G\circ\cH}=\overline G\circ(\overline{H_v})_{v\in V(G)}$ for every graph $G$ and every family $\cH=(H_v)_{v\in V(G)}$.
\end{enumerate}
\end{lemma}

\begin{proof}
The conditions $|S\cap C_H(x,y)|\ge k$, $|S\cap D_H(x,y)|\ge k$ and the two conditions of the definition are preserved when $S$ grows, which gives the first assertion of (a), and the second holds because increasing $a$ or $b$ shrinks the family of feasible sets; applied to $S\subseteq V(H)$ it gives (b), since $|V(H)\setminus N_H(x)|=|V(H)|-\deg_H(x)$ and $|N_H[x]|=\deg_H(x)+1$. For (c), the vertex $v$ of $K_1$ satisfies $v\notin N(v)$ and $v\in N[v]$, so the sets $\emptyset$ and $\{v\}$, both $k$-adjacency generators, have margins $(\mplus,\mminus)$ equal to $(0,0)$ and $(1,1)$; and if $H$ has two distinct vertices $x,y$, every $k$-adjacency generator contains $k$ vertices of $C_H(x,y)$. For (d), complementation changes neither the endpoints $x,y$ nor whether a third vertex is adjacent to exactly one of them, while the identities $V(H)\setminus N_{\overline H}(x)=N_H[x]$ and $N_{\overline H}[x]=V(H)\setminus N_H(x)$ exchange the two margins. The last assertion holds because two vertices in distinct copies $V_u,V_v$ are adjacent in $G\circ\cH$ exactly when $uv\in E(G)$, and two distinct vertices of one copy $V_u$ exactly when they are adjacent in $H_u$.
\end{proof}

\begin{example}\label{ex:tables}
Part~(c) of the preceding lemma gives the table of $K_1$; for $k=1$ its entries $\adim_1(K_1;a,b)$ are $0$ at $(0,0)$ and $1$ elsewhere. For $K_2$ with vertices $x,y$ we have $C_{K_2}(x,y)=\{x,y\}$, so a set $S$ is a $k$-adjacency generator if and only if $|S|\ge k$. Since $N[x]=N[y]=V(K_2)$, we have $\mminus(S)=|S|$, and since $V(K_2)\setminus N(x)=\{x\}$ and $V(K_2)\setminus N(y)=\{y\}$, the number $\mplus(S)$ is $1$ if $S=V(K_2)$ and $0$ otherwise. Thus $S$ is feasible for $(a,b)$ if and only if $|S|\ge k$, $|S|\ge b$, and either $a=0$ or $a=1$ and $S=V(K_2)$, whence
\begin{gather*}
\adim_1(K_2;0,b)=1\quad\text{and}\quad \adim_1(K_2;1,b)=2\qquad(0\le b\le1),\\
\adim_2(K_2;a,b)=2\qquad(0\le a\le1,\ 0\le b\le2),
\end{gather*}
while $\adim_2(K_2;2,b)=\infty$, and $\adim_k(K_2;a,b)=\infty$ for all $k\ge3$. By part~(d) of the preceding lemma, $\adim_1(\overline{K_2};a,b)=\adim_1(K_2;b,a)$, so the entries of $\overline{K_2}$ at $(0,0),(1,0),(0,1),(1,1)$ are $1,1,2,2$. Finally, let $P_3$ have centre $c$ and leaves $\ell,\ell'$. A set is a $1$-adjacency generator of $P_3$ exactly when it contains a leaf, because $C_{P_3}(\ell,\ell')=\{\ell,\ell'\}$ while $C_{P_3}(c,\ell)=C_{P_3}(c,\ell')=V(P_3)$. A single leaf $\{\ell\}$ has $\mplus(\{\ell\})=0$ (witnessed by $c$) and $\mminus(\{\ell\})=0$ (witnessed by $\ell'$), whereas $\{\ell,c\}$ has both numbers equal to $1$, so the entries of $P_3$ at $(0,0),(1,0),(0,1),(1,1)$ are $1,2,2,2$. Corollary~\ref{cor:rules}(b) below, applied to $P_3=K_1+\overline{K_2}$, gives the same values.
\end{example}

In the lower half of its range the table grows by at most one per step. The argument augments a set by one vertex, using that two vertices with few vertices of the set outside their neighbourhoods would not be distinguished $k$ times.

\begin{proposition}\label{prop:step}
Let $H$ be a graph of order $n$ and let $a,b$ be integers with $0\le a,b\le k$.
\begin{enumerate}
\item[\textup{(a)}] Assume that $a<k$ and $\adim_k(H;a,b)<\infty$. Then $\adim_k(H;a+1,b)<\infty$ if and only if $n-\Delta(H)\ge a+1$. If moreover $2a<k$ and $\adim_k(H;a+1,b)<\infty$, then $\adim_k(H;a+1,b)\le\adim_k(H;a,b)+1$.
\item[\textup{(b)}] Assume that $b<k$ and $\adim_k(H;a,b)<\infty$. Then $\adim_k(H;a,b+1)<\infty$ if and only if $\delta(H)\ge b$. If moreover $2b<k$ and $\adim_k(H;a,b+1)<\infty$, then $\adim_k(H;a,b+1)\le\adim_k(H;a,b)+1$.
\end{enumerate}
\end{proposition}

\begin{proof}
By Lemma~\ref{lem:basic}(b), $\adim_k(H;a,b)<\infty$ if and only if $V(H)$ is a $k$-adjacency generator of $H$, $n-\Delta(H)\ge a$ and $\delta(H)+1\ge b$. When this holds, $\adim_k(H;a+1,b)<\infty$ if and only if $n-\Delta(H)\ge a+1$, and $\adim_k(H;a,b+1)<\infty$ if and only if $\delta(H)\ge b$.

For the bound in (a), assume $2a<k$ and $\adim_k(H;a+1,b)<\infty$, and let $S$ be a $k$-adjacency generator of $H$ attaining $\adim_k(H;a,b)$. For distinct $x,x'$, every vertex of $C_H(x,x')$ lies outside $N_H(x)$ or outside $N_H(x')$, since $x\notin N_H(x)$ and a vertex of $N_H(x)\symdiff N_H(x')$ misses one of the two neighbourhoods. Two distinct vertices $x,x'$ with $|S\setminus N_H(x)|=|S\setminus N_H(x')|=a$ would therefore give $k\le|S\cap C_H(x,x')|\le2a<k$, so at most one vertex $x_0$ has exactly $a$ vertices of $S$ outside its neighbourhood. If there is none, $S$ itself has $\mplus_H(S)\ge a+1$. Otherwise, the first paragraph gives $|V(H)\setminus N_H(x_0)|\ge n-\Delta(H)\ge a+1>|S\setminus N_H(x_0)|$, so some vertex $w\notin S\cup N_H(x_0)$ exists, and $S\cup\{w\}$ has $a+1$ vertices outside $N_H(x_0)$ and at least $a+1$ outside $N_H(x)$ for every other $x$; by part~(a) of the same lemma it is still a $k$-adjacency generator with $\mminus_H(S\cup\{w\})\ge b$. In either case $\adim_k(H;a+1,b)\le\adim_k(H;a,b)+1$.

Part (b) is part (a) for $\overline H$ with $a$ and $b$ exchanged, as complementation transposes the table, since $n-\Delta(\overline H)=\delta(H)+1$ turns the condition $n-\Delta(\overline H)\ge b+1$ into $\delta(H)\ge b$.
\end{proof}

With monotonicity, the proposition shows that each finite increment $\adim_k(H;a+1,b)-\adim_k(H;a,b)$ with $2a<k$, and each finite increment $\adim_k(H;a,b+1)-\adim_k(H;a,b)$ with $2b<k$, is $0$ or $1$. The hypothesis $\adim_k(H;a,b)<\infty$ is needed in the finiteness equivalences: every entry of the $3$-adjacency table of $C_4$ is infinite, because two opposite vertices $x,y$ of $C_4$ have $|C_{C_4}(x,y)|=2$, although $n-\Delta=\delta=2$. Nor can the restriction $2a<k$ be dropped: the counterexamples to the conjecture on $K_1+H$ will show that increments with $2a\ge k$ can be arbitrarily large.

\section{The $k$-metric dimension of joins}\label{sec:joins}

In a join, two vertices from different factors are distinguished precisely by the vertices of their own factors that lie outside their neighbourhoods, so the factors interact only through pairwise lower bounds $a_i+a_j\ge k$ on the first margins.

\begin{theorem}\label{thm:join}
Let $r\ge 2$ and $k\ge 1$ be integers, and let $G_1,\dots,G_r$ be graphs. Then
\[
\dim_k(G_1+\dots+G_r)
= \min\Bigl\{\sum_{i=1}^r \adim_k(G_i;a_i,0) : a\in\{0,\dots,k\}^r,\ a_i+a_j\ge k\ (i\ne j)\Bigr\}.
\]
\end{theorem}

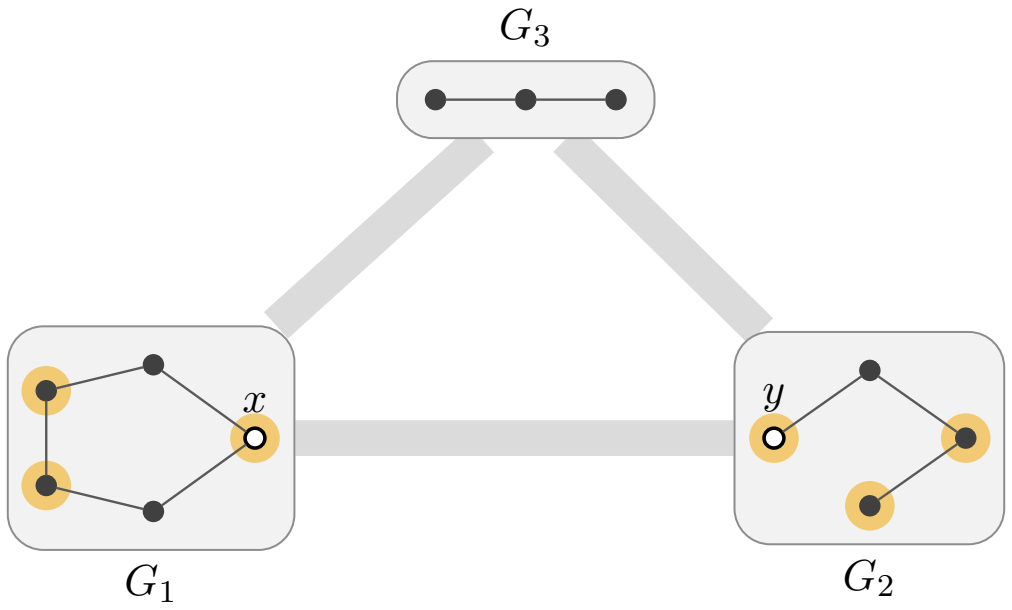
\begin{figure}[ht]
\centering
\resizebox{0.4\linewidth}{!}{%
\begin{tikzpicture}[fig]
  % G_1
  \node[mvtx, label={above:$x$}] (x) at (0.55,0) {};
  \node[vtx] (a1) at (-0.35,0.65) {};
  \node[vtx] (a2) at (-0.35,-0.65) {};
  \node[vtx] (a3) at (-1.3,0.42) {};
  \node[vtx] (a4) at (-1.3,-0.42) {};
  \draw[edge] (x) -- (a1);
  \draw[edge] (x) -- (a2);
  \draw[edge] (a1) -- (a3);
  \draw[edge] (a3) -- (a4);
  \draw[edge] (a4) -- (a2);
  % G_2
  \node[mvtx, label={above:$y$}] (y) at (5.15,0) {};
  \node[vtx] (b1) at (6.0,0.6) {};
  \node[vtx] (b2) at (6.0,-0.6) {};
  \node[vtx] (b3) at (6.85,0) {};
  \draw[edge] (y) -- (b1);
  \draw[edge] (b1) -- (b3);
  \draw[edge] (b3) -- (b2);
  % G_3
  \node[vtx] (c1) at (2.15,3.0) {};
  \node[vtx] (c2) at (2.95,3.0) {};
  \node[vtx] (c3) at (3.75,3.0) {};
  \draw[edge] (c1) -- (c2);
  \draw[edge] (c2) -- (c3);
  % factors
  \begin{pgfonlayer}{blobs}
    \node[blob, fit=(x)(a1)(a2)(a3)(a4), label=below:$G_1$] (G1) {};
    \node[blob, fit=(y)(b1)(b2)(b3), label=below:$G_2$] (G2) {};
    \node[blob, fit=(c1)(c2)(c3), label=above:$G_3$] (G3) {};
  \end{pgfonlayer}
  \begin{pgfonlayer}{bg}
    \draw[band] (G1) -- (G2);
    \draw[band] (G1) -- (G3);
    \draw[band] (G2) -- (G3);
  \end{pgfonlayer}
  % D_J(x,y)
  \hl{x}\hl{a3}\hl{a4}
  \hl{y}\hl{b2}\hl{b3}
\end{tikzpicture}}
\caption{The join $J=G_1+G_2+G_3$ and the set $D_J(x,y)$ (highlighted) for $x\in V(G_1)$ and $y\in V(G_2)$; grey bands stand for all edges between two factors.}
\label{fig:join}
\end{figure}

\begin{proof}
Write $J=G_1+\dots+G_r$, identify the copies of the factors with pairwise disjoint sets $V(G_1),\dots,V(G_r)$, and put $S_i=S\cap V(G_i)$ for $S\subseteq V(J)$. Since $r\ge2$, the join has diameter at most two, so $D_J=C_J$. Two vertices $x,y$ of one factor $G_i$ have the same neighbours outside $V(G_i)$, so $D_J(x,y)=C_{G_i}(x,y)$. For $x\in V(G_i)$ and $y\in V(G_j)$ with $i\ne j$, every vertex of a third factor is adjacent to both, whereas a vertex $w$ of $G_i$ is adjacent to $y$ and therefore distinguishes $x$ and $y$ exactly when $w\notin N_{G_i}(x)$ (the case $w=x$ included), and symmetrically for the vertices of $G_j$; thus (see Figure~\ref{fig:join})
\[
D_J(x,y) = \bigl(V(G_i)\setminus N_{G_i}(x)\bigr) \sqcup \bigl(V(G_j)\setminus N_{G_j}(y)\bigr).
\]
As $x$ and $y$ vary independently, $S$ is a $k$-metric generator of $J$ if and only if every $S_i$ is a $k$-adjacency generator of $G_i$ and $\mplus_{G_i}(S_i)+\mplus_{G_j}(S_j)\ge k$ for all $i\ne j$.

For a vector $a$ as in the statement with finite entries $\adim_k(G_i;a_i,0)$, the union of $k$-adjacency generators $S_i$ of the $G_i$ with $\mplus_{G_i}(S_i)\ge a_i$ and $|S_i|=\adim_k(G_i;a_i,0)$ is therefore a $k$-metric generator of $J$, so $\dim_k(J)$ is at most the right-hand side. Conversely, let $S$ be a $k$-metric generator of $J$ and $a_i=\min\{k,\mplus_{G_i}(S_i)\}$. If $a_i=k$ or $a_j=k$, then $a_i+a_j\ge k$, and otherwise $a_i+a_j=\mplus_{G_i}(S_i)+\mplus_{G_j}(S_j)\ge k$; so $a$ is a vector as in the statement, and $|S|=\sum_i|S_i|\ge\sum_i\adim_k(G_i;a_i,0)$. If $J$ has no $k$-metric generator, the first inequality shows that the right-hand side is $\infty$ as well.
\end{proof}

% fig_join.tex -- Theorem thm:join, Case 2 of the proof.
% G_1 = C_5 (x a1 a3 a4 a2), G_2 = path on y b1 b3 b2, G_3 = path c1 c2 c3.

Several special cases of the preceding theorem were known. For $k=1$, the set $V(G)$ is a $1$-adjacency generator of $G$ with $|V(G)|-\Delta(G)\ge1$, so both $\adim_1(G)$ and $\adim_1(G;1,0)$ are finite, and Proposition~\ref{prop:step}(a) gives $\adim_1(G;1,0)\le\adim_1(G)+1$, with equality exactly when every $1$-adjacency basis of $G$ lies in the neighbourhood of some vertex; with this, the case $r=2$ of the theorem is \cite[Proposition~45]{ERR16} for two non-trivial factors, and the case $k=1$ for any number of factors is contained in the algorithms for cographs \cite{ELW15} and for bounded modular width \cite{BFGR17}. For $k=2$ and two connected non-trivial factors, $\dim_2(G+H)$ was determined in~\cite{CR21}, and for $r=2$, \cite[Theorem~47]{ERR16} characterises when the minimum equals $\adim_k(G)+\adim_k(H)$. Since $\adim_k(G_i;a,0)\ge\adim_k(G_i)$ for every $a\ge0$, the theorem also yields the lower bound $\sum_{i=1}^r\adim_k(G_i)\le\dim_k(G_1+\dots+G_r)$, established for non-trivial factors in \cite[Theorem~44(i)]{ERR16} and \cite[Theorem~11]{EYR16lex}.

The minimum in the preceding theorem involves only non-decreasing functions of single coordinates and symmetric pairwise constraints, so it collapses to a minimum with at most one exceptional coordinate. We isolate this numerical fact, which serves again for twin classes in lexicographic products.

\begin{lemma}\label{lem:pivot}
Let $r\ge2$ and let $f_1,\dots,f_r\colon\{0,\dots,k\}\to\N\cup\{\infty\}$ be non-decreasing. Then the minimum of $\sum_{i=1}^r f_i(c_i)$ over all $c\in\{0,\dots,k\}^r$ with $c_i+c_j\ge k$ for all $i\ne j$ equals
\[
\min_{1\le i\le r}\ \min_{0\le t\le\lfloor k/2\rfloor}\Bigl[f_i(t)+\sum_{j\ne i}f_j(k-t)\Bigr].
\]
\end{lemma}

\begin{proof}
Every vector with one entry $t\le\lfloor k/2\rfloor$ and all other entries $k-t$ satisfies the constraints, because $t+(k-t)=k$ and $2(k-t)\ge k$. Conversely, let $c$ satisfy the constraints, let $c_i$ be a least entry, and put $t=\min\{c_i,\lfloor k/2\rfloor\}$. For $j\ne i$, minimality and the constraint give
\[
c_j\ge\max\{c_i,\,k-c_i\}\ge\max\{\lceil k/2\rceil,\,k-c_i\}=k-t,
\]
and $c_i\ge t$, so $c$ dominates, entry by entry, the vector with $t$ at $i$ and $k-t$ elsewhere. Since the $f_j$ are non-decreasing, $\sum_jf_j(c_j)\ge f_i(t)+\sum_{j\ne i}f_j(k-t)$.
\end{proof}

\begin{corollary}\label{cor:pivot}
Under the hypotheses of Theorem~\ref{thm:join},
\[
\dim_k(G_1+\dots+G_r)
= \min_{1\le i\le r}\,\min_{0\le t\le \lfloor k/2\rfloor}
\biggl[\adim_k(G_i;t,0) + \sum_{j\ne i} \adim_k(G_j;k-t,0)\biggr].
\]
In particular, for any two graphs $G$ and $H$ and any integer $k\ge 1$,
\[
\dim_k(G+H) = \min_{0\le a\le k}\bigl[\adim_k(G;a,0) + \adim_k(H;k-a,0)\bigr]
\]
and
\[
\dim_k(K_1+G) = \min\bigl\{\adim_k(G;k,0),\, 1+\adim_k(G;k-1,0)\bigr\}.
\]
\end{corollary}

\begin{proof}
The first identity is the theorem combined with the preceding lemma for the functions $\adim_k(G_i;\cdot,0)$, which are non-decreasing by monotonicity of the table. For two factors, the least admissible second coordinate for a given first coordinate $a$ is $k-a$, so by monotonicity the minimum is the stated minimum over $a$; and for the factors $K_1$ and $G$, the table of $K_1$ leaves only the terms $a=0$ and $a=1$, with $\adim_k(K_1;0,0)=0$ and $\adim_k(K_1;1,0)=1$.
\end{proof}

For $K_1+G$ the last identity shows that $\dim_k(K_1+G)=\adim_k(G)$ exactly when $\adim_k(G;k,0)=\adim_k(G)$, which is Theorem~26 of \cite{ERR16}. Under the hypotheses of \cite[Proposition~36]{ERR16}, every $k$-adjacency basis $A$ of $G$ satisfies $\min_{h}|A\setminus N_G(h)|=k-1$, so $\adim_k(G;k-1,0)=\adim_k(G)<\adim_k(G;k,0)$, and the identity yields its conclusion $\dim_k(K_1+G)=\adim_k(G)+1$. Since $K_1+G$ has diameter at most two, the diameter-two identity gives $\dim_k(K_1+G)=\adim_k(K_1+G)$, so the same formula evaluates $\adim_k(K_1+G)$.

\begin{corollary}\label{cor:equal}
For every integer $\ell\ge 2$, every graph $H$ and every integer $k\ge 1$,
\[
\dim_k(K_\ell\circ H)
= \min_{0\le j\le \lfloor k/2\rfloor}
\bigl[\adim_k(H;j,0) + (\ell-1)\adim_k(H;k-j,0)\bigr].
\]
\end{corollary}

\begin{proof}
The graph $K_\ell\circ H$ is the join of $\ell$ copies of $H$, so in the pivot formula all choices of the exceptional index give the same value.
\end{proof}

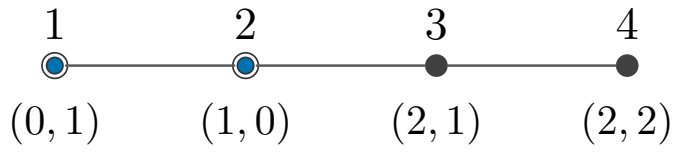
\begin{figure}[ht]
\centering
\resizebox{0.27\linewidth}{!}{%
\begin{tikzpicture}[fig]
  \node[svtx, label=above:$1$] (v1) at (0,0) {};
  \node[svtx, label=above:$2$] (v2) at (1.6,0) {};
  \node[vtx,  label=above:$3$] (v3) at (3.2,0) {};
  \node[vtx,  label=above:$4$] (v4) at (4.8,0) {};
  \draw[edge] (v1) -- (v2);
  \draw[edge] (v2) -- (v3);
  \draw[edge] (v3) -- (v4);
  % VEC v1 (0,1)  v2 (1,0)  v3 (2,1)  v4 (2,2)
  \node[note, below=5pt of v1] {$(0,1)$};
  \node[note, below=5pt of v2] {$(1,0)$};
  \node[note, below=5pt of v3] {$(2,1)$};
  \node[note, below=5pt of v4] {$(2,2)$};
\end{tikzpicture}}
\caption{A $1$-adjacency basis $\{1,2\}$ of $P_4$ (ringed), with the adjacency distances of each vertex to $1$ and $2$.}
\label{fig:p4}
\end{figure}

The hypothesis $\ell\ge2$ cannot be dropped: $K_1\circ H=H$, whereas for $\ell=1$ the right-hand side reduces by monotonicity to $\adim_k(H)$, and $\dim_1(P_4)=1<2=\adim_1(P_4)$. Indeed, an end-vertex of $P_4$ is a metric generator, no single vertex of $P_4$ is a $1$-adjacency generator (two other vertices have the same adjacency distance to it), and two adjacent vertices at one end form one (Figure~\ref{fig:p4}).

% fig_p4.tex -- paragraph after Corollary cor:equal. P_4 = 1 2 3 4, S = {1,2}.

\begin{remark}\label{rem:thesis}
Theorems~3.95 and~3.96 of~\cite{EM16thesis} (see also~\cite{EYR16rel}) state, under complementary hypotheses on $H$, that $\dim_2(G\circ H)=\dim_2(G\circ\overline{H})$ and that both equal a formula in $\adim_2(H)$ and the twin classes of $G$; the equality $\dim_2(G\circ H)=\dim_2(G\circ\overline{H})$ fails in general. Consider $G=K_2$ and the graph $H$ on vertex set $\{0,\dots,7\}$ with edge set
\[
\{05,07,12,13,15,17,23,24,25,27,35,36,45,46,47,56\},
\]
which satisfies the hypotheses of Theorem~3.95 of~\cite{EM16thesis}, so that $\overline{H}$ satisfies those of Theorem~3.96 by~\cite[Remark~3.84]{EM16thesis}. A direct computation over the $2^8$ subsets of $V(H)$ gives
\begin{gather*}
\bigl(\adim_2(H;0,0),\,\adim_2(H;1,0),\,\adim_2(H;2,0)\bigr)=(4,5,6)
\quad\text{and}\\
\bigl(\adim_2(H;0,0),\,\adim_2(H;0,1),\,\adim_2(H;0,2)\bigr)=(4,5,5).
\end{gather*}
Since $K_2\circ H=H+H$ and $K_2\circ\overline{H}=\overline{H}+\overline{H}$, Corollary~\ref{cor:pivot} gives $\dim_2(K_2\circ H)=\min\{4+6,\,5+5\}=10$, whereas $\adim_2(\overline{H};a,0)=\adim_2(H;0,a)$ for $a\in\{0,1,2\}$ by Lemma~\ref{lem:basic}(d), whence $\dim_2(K_2\circ\overline{H})=\min\{4+5,\,5+5\}=9$. In terms of the table, the properties $\mathcal{P}_3$, $\mathcal{P}_4$, $\mathcal{P}_5$ and $\neg\mathcal{P}_6$ of~\cite[p.~98]{EM16thesis} read $\adim_2(H;1,0)>\adim_2(H)$, $\adim_2(H;0,1)>\adim_2(H)$, $\adim_2(H;2,0)\ge\adim_2(H)+2$ and $\adim_2(H;0,2)\le\adim_2(H)+1$, which the values above satisfy. The formula of~\cite[Theorem~3.95]{EM16thesis} gives $2\cdot4+2=10=\dim_2(K_2\circ H)$, so it is the value of $\dim_2(K_2\circ\overline{H})$ that differs.
\end{remark}

\section{Lexicographic products with arbitrary factors}\label{sec:lex}

\begin{figure}[ht]
\centering
\resizebox{0.5\linewidth}{!}{%
\begin{tikzpicture}[fig]
  % panel A: d_G(u,v)=1, u=g2, v=g3, p=(u,h2), q=(v,h3)
  \node[vtx] (A11) at (-0.20,0.90) {};
  \node[vtx] (A12) at (0.20,0.30) {};
  \node[vtx] (A13) at (-0.20,-0.30) {};
  \node[vtx] (A14) at (0.20,-0.90) {};
  \draw[edge] (A11) -- (A12);
  \draw[edge] (A12) -- (A13);
  \draw[edge] (A13) -- (A14);
  \node[vtx] (A21) at (2.40,0.90) {};
  \node[mvtx, label={right:$p$}] (A22) at (2.80,0.30) {};
  \node[vtx] (A23) at (2.40,-0.30) {};
  \node[vtx] (A24) at (2.80,-0.90) {};
  \draw[edge] (A21) -- (A22);
  \draw[edge] (A22) -- (A23);
  \draw[edge] (A23) -- (A24);
  \node[vtx] (A31) at (5.00,0.90) {};
  \node[vtx] (A32) at (5.40,0.30) {};
  \node[mvtx, label={right:$q$}] (A33) at (5.00,-0.30) {};
  \node[vtx] (A34) at (5.40,-0.90) {};
  \draw[edge] (A31) -- (A32);
  \draw[edge] (A32) -- (A33);
  \draw[edge] (A33) -- (A34);
  \node[vtx] (A41) at (7.60,0.90) {};
  \node[vtx] (A42) at (8.00,0.30) {};
  \node[vtx] (A43) at (7.60,-0.30) {};
  \node[vtx] (A44) at (8.00,-0.90) {};
  \draw[edge] (A41) -- (A42);
  \draw[edge] (A42) -- (A43);
  \draw[edge] (A43) -- (A44);
  \begin{pgfonlayer}{blobs}
    \node[blob, fit=(A11)(A12)(A13)(A14), label=below:$V_w$] (cA1) {};
    \node[blob, fit=(A21)(A22)(A23)(A24), label=below:$V_u$] (cA2) {};
    \node[blob, fit=(A31)(A32)(A33)(A34), label=below:$V_v$] (cA3) {};
    \node[blob, fit=(A41)(A42)(A43)(A44), label=below:$V_{w'}$] (cA4) {};
  \end{pgfonlayer}
  \begin{pgfonlayer}{bg}
    \draw[band] (cA1) -- (cA2);
    \draw[band] (cA2) -- (cA3);
    \draw[band] (cA3) -- (cA4);
  \end{pgfonlayer}
  \node[note, anchor=east, align=right] at (-1.0,0.00) {$d_G(u,v)=1$};
  \hl{A22}\hl{A24}\hl{A31}\hl{A33}\hl{A11}\hl{A12}\hl{A13}\hl{A14}\hl{A41}\hl{A42}\hl{A43}\hl{A44}
  % panel B: d_G(u,v)=2, u=g1, v=g3, p=(u,h2), q=(v,h3)
  \node[vtx] (B11) at (-0.20,-2.70) {};
  \node[mvtx, label={right:$p$}] (B12) at (0.20,-3.30) {};
  \node[vtx] (B13) at (-0.20,-3.90) {};
  \node[vtx] (B14) at (0.20,-4.50) {};
  \draw[edge] (B11) -- (B12);
  \draw[edge] (B12) -- (B13);
  \draw[edge] (B13) -- (B14);
  \node[vtx] (B21) at (2.40,-2.70) {};
  \node[vtx] (B22) at (2.80,-3.30) {};
  \node[vtx] (B23) at (2.40,-3.90) {};
  \node[vtx] (B24) at (2.80,-4.50) {};
  \draw[edge] (B21) -- (B22);
  \draw[edge] (B22) -- (B23);
  \draw[edge] (B23) -- (B24);
  \node[vtx] (B31) at (5.00,-2.70) {};
  \node[vtx] (B32) at (5.40,-3.30) {};
  \node[mvtx, label={right:$q$}] (B33) at (5.00,-3.90) {};
  \node[vtx] (B34) at (5.40,-4.50) {};
  \draw[edge] (B31) -- (B32);
  \draw[edge] (B32) -- (B33);
  \draw[edge] (B33) -- (B34);
  \node[vtx] (B41) at (7.60,-2.70) {};
  \node[vtx] (B42) at (8.00,-3.30) {};
  \node[vtx] (B43) at (7.60,-3.90) {};
  \node[vtx] (B44) at (8.00,-4.50) {};
  \draw[edge] (B41) -- (B42);
  \draw[edge] (B42) -- (B43);
  \draw[edge] (B43) -- (B44);
  \begin{pgfonlayer}{blobs}
    \node[blob, fit=(B11)(B12)(B13)(B14), label=below:$V_u$] (cB1) {};
    \node[blob, fit=(B21)(B22)(B23)(B24), label=below:$V_w$] (cB2) {};
    \node[blob, fit=(B31)(B32)(B33)(B34), label=below:$V_v$] (cB3) {};
    \node[blob, fit=(B41)(B42)(B43)(B44), label=below:$V_{w'}$] (cB4) {};
  \end{pgfonlayer}
  \begin{pgfonlayer}{bg}
    \draw[band] (cB1) -- (cB2);
    \draw[band] (cB2) -- (cB3);
    \draw[band] (cB3) -- (cB4);
  \end{pgfonlayer}
  \node[note, anchor=east, align=right] at (-1.0,-3.60) {$d_G(u,v)=2$};
  \hl{B11}\hl{B12}\hl{B13}\hl{B32}\hl{B33}\hl{B34}\hl{B41}\hl{B42}\hl{B43}\hl{B44}
  % panel C: d_G(u,v)=3, u=g1, v=g4, p=(u,h2), q=(v,h3)
  \node[vtx] (C11) at (-0.20,-6.30) {};
  \node[mvtx, label={right:$p$}] (C12) at (0.20,-6.90) {};
  \node[vtx] (C13) at (-0.20,-7.50) {};
  \node[vtx] (C14) at (0.20,-8.10) {};
  \draw[edge] (C11) -- (C12);
  \draw[edge] (C12) -- (C13);
  \draw[edge] (C13) -- (C14);
  \node[vtx] (C21) at (2.40,-6.30) {};
  \node[vtx] (C22) at (2.80,-6.90) {};
  \node[vtx] (C23) at (2.40,-7.50) {};
  \node[vtx] (C24) at (2.80,-8.10) {};
  \draw[edge] (C21) -- (C22);
  \draw[edge] (C22) -- (C23);
  \draw[edge] (C23) -- (C24);
  \node[vtx] (C31) at (5.00,-6.30) {};
  \node[vtx] (C32) at (5.40,-6.90) {};
  \node[vtx] (C33) at (5.00,-7.50) {};
  \node[vtx] (C34) at (5.40,-8.10) {};
  \draw[edge] (C31) -- (C32);
  \draw[edge] (C32) -- (C33);
  \draw[edge] (C33) -- (C34);
  \node[vtx] (C41) at (7.60,-6.30) {};
  \node[vtx] (C42) at (8.00,-6.90) {};
  \node[mvtx, label={right:$q$}] (C43) at (7.60,-7.50) {};
  \node[vtx] (C44) at (8.00,-8.10) {};
  \draw[edge] (C41) -- (C42);
  \draw[edge] (C42) -- (C43);
  \draw[edge] (C43) -- (C44);
  \begin{pgfonlayer}{blobs}
    \node[blob, fit=(C11)(C12)(C13)(C14), label=below:$V_u$] (cC1) {};
    \node[blob, fit=(C21)(C22)(C23)(C24), label=below:$V_w$] (cC2) {};
    \node[blob, fit=(C31)(C32)(C33)(C34), label=below:$V_{w'}$] (cC3) {};
    \node[blob, fit=(C41)(C42)(C43)(C44), label=below:$V_v$] (cC4) {};
  \end{pgfonlayer}
  \begin{pgfonlayer}{bg}
    \draw[band] (cC1) -- (cC2);
    \draw[band] (cC2) -- (cC3);
    \draw[band] (cC3) -- (cC4);
  \end{pgfonlayer}
  \node[note, anchor=east, align=right] at (-1.0,-7.20) {$d_G(u,v)=3$};
  \hl{C11}\hl{C12}\hl{C13}\hl{C14}\hl{C41}\hl{C42}\hl{C43}\hl{C44}\hl{C21}\hl{C22}\hl{C23}\hl{C24}\hl{C31}\hl{C32}\hl{C33}\hl{C34}
\end{tikzpicture}}
\caption{The sets $D_\Gamma(p,q)$ (highlighted) in $P_4\circ P_4$ for vertices $p$ and $q$ in different copies; grey bands stand for all edges between two copies.}
\label{fig:lex}
\end{figure}
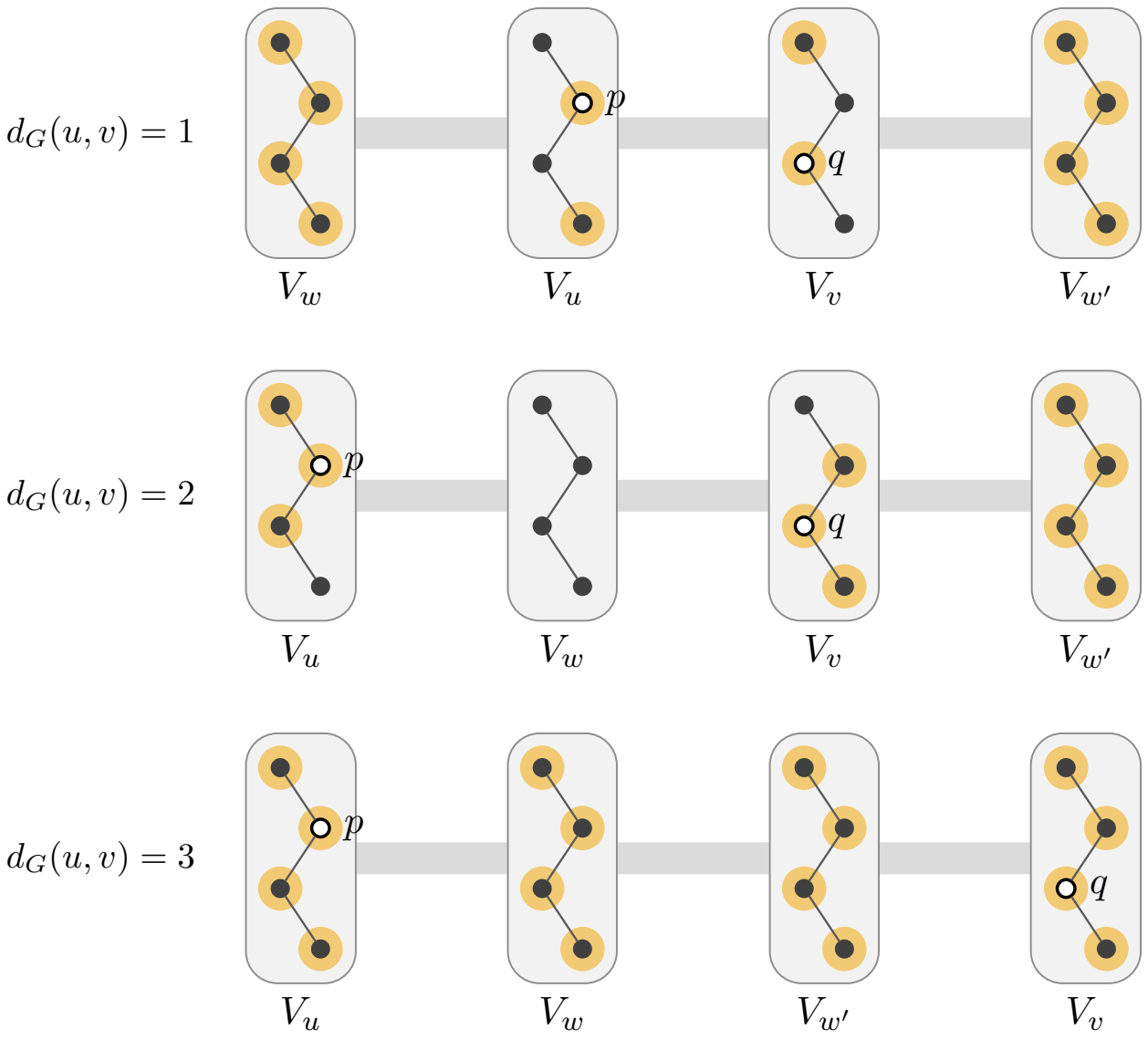

Two vertices in distinct copies $V_u$ and $V_v$ of a lexicographic product are distinguished by whole copies $V_w$ of other factors, together with the vertices of their own copies that lie outside the open neighbourhood, inside the closed neighbourhood, or anywhere in the copy, according as $u$ and $v$ are at distance $1$, $2$, or at least $3$ (Figure~\ref{fig:lex}). This turns $\dim_k(G\circ\cH)$, for connected $G$, and the $k$-adjacency table of $G\circ\cH$, for any $G$, into optima of integer programs whose data are $G$ and the tables of the factors. Throughout this section, $G$ is a graph, $\cH=(H_v)_{v\in V(G)}$ is a family of graphs, $\Gamma=G\circ\cH$, and $k\ge1$; for $S\subseteq V(\Gamma)$ and $u\in V(G)$ we write $S_u=\{x\in V(H_u):(u,x)\in S\}$ and $s_u=|S_u|$. Whenever distances are used, $G$ is assumed to be connected with at least two vertices.

% fig_lex.tex -- Lemma lem:copies (b). Base graph G = P_4 = g1 g2 g3 g4, every factor H = P_4 = h1 h2 h3 h4.
% Node Pci = vertex (g_c, h_i) in panel P; blob cPc = copy V_{g_c} in panel P.

\begin{lemma}\label{lem:distance}
If $G$ is connected and has at least two vertices, then $\Gamma$ is connected, and for any two vertices $p=(u,x)$ and $q=(v,y)$ of $\Gamma$,
\[
d_\Gamma(p,q)=
\begin{cases}
d_G(u,v) & \text{if } u\ne v,\\
a_{H_u}(x,y) & \text{if } u=v.
\end{cases}
\]
\end{lemma}

\begin{proof}
This is the usual distance formula for lexicographic products (see~\cite{HIK11} and~\cite{EYR16lex}). Between different copies, a path of $\Gamma$ projects to a walk of $G$ that is no longer, and a shortest path of $G$ lifts to $\Gamma$. Factors may be disconnected here, but two non-adjacent vertices of one copy $V_u$ still have a common neighbour in the copy of any neighbour of $u$ in $G$, which exists because $G$ is connected with at least two vertices.
\end{proof}

The adjacency distance in $\Gamma$ satisfies the same formula for every graph $G$: directly from the definition of $\Gamma$, $a_\Gamma((u,x),(v,y))$ is $a_G(u,v)$ if $u\ne v$ and $a_{H_u}(x,y)$ if $u=v$. This gives the following description of the vertices that distinguish two vertices of $\Gamma$.

\begin{lemma}\label{lem:copies}
Let $p=(u,x)$ and $q=(v,y)$ be distinct vertices of $\Gamma$.
\begin{enumerate}
\item[\textup{(a)}] If $u=v$, then $C_\Gamma(p,q)=\{u\}\times C_{H_u}(x,y)$, and also $D_\Gamma(p,q)=\{u\}\times C_{H_u}(x,y)$ when $G$ is connected with at least two vertices.
\item[\textup{(b)}] Let $u\ne v$. For every $w\in V(G)\setminus\{u,v\}$, the set $C_\Gamma(p,q)\cap V_w$ is $V_w$ if $w\in C_G(u,v)$ and empty otherwise, and
\[
C_\Gamma(p,q)\cap V_u=
\begin{cases}
\{u\}\times\bigl(V(H_u)\setminus N_{H_u}(x)\bigr) & \text{if } uv\in E(G),\\
\{u\}\times N_{H_u}[x] & \text{if } uv\notin E(G).
\end{cases}
\]
If $G$ is connected with at least two vertices and $d=d_G(u,v)$, then for every $w\in V(G)\setminus\{u,v\}$ the set $D_\Gamma(p,q)\cap V_w$ is $V_w$ if $w\in D_G(u,v)$ and empty otherwise, and
\[
D_\Gamma(p,q)\cap V_u=
\begin{cases}
\{u\}\times\bigl(V(H_u)\setminus N_{H_u}(x)\bigr) & \text{if } d=1,\\
\{u\}\times N_{H_u}[x] & \text{if } d=2,\\
V_u & \text{if } d\ge 3.
\end{cases}
\]
In both cases the same holds for $V_v$ with $y$ in place of $x$.
\item[\textup{(c)}] For every $S\subseteq V(\Gamma)$ and every vertex $p=(u,x)$ of $\Gamma$,
\[
  |S\setminus N_\Gamma(p)| = |S_u\setminus N_{H_u}(x)| + \sum_{w\notin N_G[u]} s_w
  \qquad\text{and}\qquad
  |S\cap N_\Gamma[p]| = |S_u\cap N_{H_u}[x]| + \sum_{w\in N_G(u)} s_w,
\]
and consequently
\[
  \mplus_\Gamma(S) = \min_{u\in V(G)}\Bigl(\mplus_{H_u}(S_u) + \sum_{w\notin N_G[u]} s_w\Bigr)
  \qquad\text{and}\qquad
  \mminus_\Gamma(S) = \min_{u\in V(G)}\Bigl(\mminus_{H_u}(S_u) + \sum_{w\in N_G(u)} s_w\Bigr).
\]
\end{enumerate}
\end{lemma}

\begin{proof}
We prove the statements on $D_\Gamma$; since $a_\Gamma$ obeys the same formula as $d_\Gamma$ and takes only the values $0$, $1$ and $2$, the same argument with $C_G(u,v)$ in place of $D_G(u,v)$ gives those on $C_\Gamma$. For~(a), a vertex $(w,z)$ with $w\ne u$ is at distance $d_G(w,u)$ from both $p$ and $q$, while a vertex $(u,z)$ is at distances $a_{H_u}(z,x)$ and $a_{H_u}(z,y)$ from them. For~(b), a vertex $(w,z)$ with $w\notin\{u,v\}$ is at distances $d_G(w,u)$ and $d_G(w,v)$ from $p$ and $q$, independently of $z$, whereas a vertex $(u,z)$ is at distance $a_{H_u}(z,x)\in\{0,1,2\}$ from $p$ and $d$ from $q$; so it distinguishes them exactly when $z\notin N_{H_u}(x)$ if $d=1$ (the case $z=x$ included), when $z\in N_{H_u}[x]$ if $d=2$, and always if $d\ge3$. For~(c), the open neighbourhood of $p=(u,x)$ is $(\{u\}\times N_{H_u}(x))\cup\bigcup_{w\in N_G(u)}V_w$, and splitting $S$ along the copies gives the two identities; their sums over $w$ do not depend on $x$, so minimising over $x$ and then over $u$ gives the formulas for $\mplus_\Gamma(S)$ and $\mminus_\Gamma(S)$.
\end{proof}

\begin{theorem}\label{thm:program}
Let $A,B$ be integers with $0\le A,B\le k$. For integers $s_v,a_v,b_v$ \textup{(}$v\in V(G)$\textup{)} consider the conditions
\begin{gather}
0\le a_v,b_v\le k\quad\text{and}\quad \adim_k(H_v;a_v,b_v)\le s_v\le|V(H_v)|\qquad(v\in V(G)),\label{eq:local}\\
\sum_{w\in X_{uv}}s_w+\lambda_{uv}\ge k\qquad(u,v\in V(G),\ u\ne v),\label{eq:pair}\\
a_u+\sum_{w\notin N_G[u]}s_w\ge A\quad\text{and}\quad b_u+\sum_{w\in N_G(u)}s_w\ge B\qquad(u\in V(G)).\label{eq:margin}
\end{gather}
\begin{enumerate}
\item[\textup{(a)}] If $G$ is connected and has at least two vertices, then $\dim_k(\Gamma)$ is the minimum of $\sum_{v\in V(G)}s_v$ subject to \eqref{eq:local} and \eqref{eq:pair}, where $X_{uv}=D_G(u,v)\setminus\{u,v\}$ and
\[
\lambda_{uv}=
\begin{cases}
a_u+a_v & \text{if } d_G(u,v)=1,\\
b_u+b_v & \text{if } d_G(u,v)=2,\\
s_u+s_v & \text{if } d_G(u,v)\ge 3.
\end{cases}
\]
In particular, $\Gamma$ has no $k$-metric generator if and only if no integers satisfy \eqref{eq:local} and \eqref{eq:pair}.
\item[\textup{(b)}] For every graph $G$, the entry $\adim_k(\Gamma;A,B)$ is the minimum of $\sum_{v\in V(G)}s_v$ subject to \eqref{eq:local}, \eqref{eq:pair} and \eqref{eq:margin}, where $X_{uv}=C_G(u,v)\setminus\{u,v\}$ and $\lambda_{uv}$ is $a_u+a_v$ if $uv\in E(G)$ and $b_u+b_v$ if $uv\notin E(G)$.
\end{enumerate}
\end{theorem}

\begin{proof}
Let $S\subseteq V(\Gamma)$ and consider the numbers
\begin{equation}\label{eq:numbers}
s_v=|S_v|,\qquad a_v=\mplus_{H_v}(S_v),\qquad b_v=\mminus_{H_v}(S_v)\qquad(v\in V(G)).
\end{equation}
We call~\eqref{eq:local}, \eqref{eq:pair} and~\eqref{eq:margin} the local bounds, the pair constraints and the margin constraints. By Lemma~\ref{lem:copies}(a), $S$ meets $D_\Gamma(p,q)$, respectively $C_\Gamma(p,q)$, in at least $k$ vertices for all distinct $p,q$ of one copy $V_v$ if and only if $S_v$ is a $k$-adjacency generator of $H_v$ (a vacuous condition when $H_v=K_1$). For distinct $u,v\in V(G)$, part~(b) of the same lemma shows that the number of vertices of $S$ distinguishing $(u,x)$ and $(v,y)$ is $\sum_{w\in X_{uv}}s_w$ plus the number of vertices of $S_u$ outside $N_{H_u}(x)$, inside $N_{H_u}[x]$, or in all of $V(H_u)$, according to the case, plus the corresponding number for $S_v$ and $y$. Since $x$ and $y$ vary independently, the least value of this number is the left-hand side of the pair constraint evaluated at the numbers in the last display. In case~(b), part~(c) of the lemma shows likewise that $\mplus_\Gamma(S)\ge A$ and $\mminus_\Gamma(S)\ge B$ if and only if these numbers satisfy the margin constraints. Thus $S$ is a $k$-metric generator of $\Gamma$ in case~(a), and a $k$-adjacency generator of $\Gamma$ with $\mplus_\Gamma(S)\ge A$ and $\mminus_\Gamma(S)\ge B$ in case~(b), if and only if every $S_v$ is a $k$-adjacency generator of $H_v$ and these numbers satisfy the pair constraints, together with the margin constraints in case~(b).

The margins may exceed $k$. For a set $S$ of the kind just characterised we therefore keep $s_v=|S_v|$ and cap them, putting $a_v=\min\{k,\mplus_{H_v}(S_v)\}$ and $b_v=\min\{k,\mminus_{H_v}(S_v)\}$; then $S_v$ witnesses $\adim_k(H_v;a_v,b_v)\le s_v\le|V(H_v)|$, so the local bounds hold. Capping preserves the pair and margin constraints, since each of these inequalities bounds a sum of non-negative terms from below by at most $k$: either a capped term already equals $k$, or no term has changed. Hence the program has a feasible point of value $|S|$.

Conversely, let $(s_v,a_v,b_v)_{v\in V(G)}$ be feasible. For every $v$ choose a $k$-adjacency generator of $H_v$ with margins at least $a_v$ and $b_v$ and of size $\adim_k(H_v;a_v,b_v)\le s_v\le|V(H_v)|$, and add further vertices of $H_v$ until it has $s_v$ vertices; by monotonicity the resulting set $S_v$ is still a $k$-adjacency generator of $H_v$ with $\mplus_{H_v}(S_v)\ge a_v$ and $\mminus_{H_v}(S_v)\ge b_v$. The left-hand sides of the pair and margin constraints do not decrease when $a_v$ and $b_v$ are replaced by these actual margins, so by the characterisation $S=\bigcup_{v}(\{v\}\times S_v)$ is a set of the required kind with $|S|=\sum_vs_v$. The two constructions prove (a) and (b), and in case~(a) they show that the conditions are satisfiable exactly when $\Gamma$ has a $k$-metric generator.
\end{proof}

If the factor $H_v$ is trivial, the table of $K_1$ reduces the local bounds at $v$ to $s_v\in\{0,1\}$ and $a_v,b_v\le s_v$: when the single vertex of $V_v$ is chosen, it is both a non-neighbour of itself and an element of its own closed neighbourhood. If $G$ is connected, has at least two vertices and $\diam(G)\le2$, then the two programs coincide at $(A,B)=(0,0)$, in accordance with the diameter-two identity, because $D_G=C_G$, no pair is at distance at least $3$, and the margin constraints are vacuous for $A=B=0$. For $G=K_r$ all pairs are at distance $1$ and $D_G(u,v)=\{u,v\}$, so the pair constraints read $a_u+a_v\ge k$ and the variables $b_v$ occur only in the local bounds; setting them to $0$ relaxes the lower bound on $s_v$ and leaves every pair constraint unchanged, and with $s_v=\adim_k(H_v;a_v,0)$ part~(a) gives back Theorem~\ref{thm:join}.

For $k=1$, part~(a) corresponds to the case of a prime node in the proof of Theorem~2 of Belmonte, Fomin, Golovach and Ramanujan~\cite{BFGR17}, where the quotient is arbitrary and trivial modules are allowed. When all factors are non-trivial, Estrada-Moreno, Yero and Rodr\'{\i}guez-Vel\'azquez determined when $\Gamma$ has a $k$-metric generator \cite[Theorem~5]{EYR16lex} and gave conditions under which $\dim_k(\Gamma)=\sum_{v\in V(G)}\adim_k(H_v)$ \cite[Theorem~13]{EYR16lex}; Theorem~3.72 of~\cite{EM16thesis} shows that these conditions are also necessary.

These programs still involve the orders of the factors and many constraints that hold automatically, because a non-trivial factor contributes at least $k$ vertices to any generator. We now remove both. Let
\[
T=\{v\in V(G):H_v=K_1\}
\]
be the set of vertices of $G$ that carry trivial factors.

\begin{corollary}\label{thm:reduced}
Each minimum in Theorem~\ref{thm:program} is unchanged if the program is modified as follows:
\begin{enumerate}
\item[\textup{(i)}] for $v\in T$, the variables are restricted to $s_v\in\{0,1\}$ and $a_v=b_v=s_v$;
\item[\textup{(ii)}] for $v\notin T$, the variable $s_v$ is replaced by $\adim_k(H_v;a_v,b_v)$, and the bound $s_v\le|V(H_v)|$ is dropped;
\item[\textup{(iii)}] every inequality of~\eqref{eq:pair} and~\eqref{eq:margin} whose left-hand side, with $\lambda_{uv}$ written out (so that it contains $s_u$ and $s_v$ when $\lambda_{uv}=s_u+s_v$), contains $s_w$ for some $w\notin T$ is omitted.
\end{enumerate}
If $\adim_k(H_v)=\infty$ for some $v\in V(G)$, then $\adim_k(\Gamma;A,B)=\infty$ for all $0\le A,B\le k$. Since $H_v=K_1$ if and only if $\adim_k(H_v)=0$, the modified programs, and therefore $\dim_k(\Gamma)$ for connected $G$ with at least two vertices and the whole $k$-adjacency table of $\Gamma$ for every $G$, are determined by $G$, $k$ and the $k$-adjacency tables of the factors.
\end{corollary}

\begin{proof}
On the set defined by the local bounds, every term $s_w$ with $w\notin T$ is at least $k$, since every entry of the table of a non-trivial factor is at least $k$. A pair or margin constraint containing such a term therefore holds automatically, as its other terms are non-negative and its right-hand side $k$, $A$ or $B$ is at most $k$, and omitting all these inequalities, as in~(iii), changes nothing. In what remains, a variable $s_v$ with $v\notin T$ occurs only in the local bounds and in the objective, so its best value is $\adim_k(H_v;a_v,b_v)$; a finite entry is the size of a subset of $V(H_v)$, so the bound $s_v\le|V(H_v)|$ is automatic, and an infinite entry gives no finite value. This is~(ii). For $v\in T$, the local bounds say that $s_v\in\{0,1\}$ and $a_v,b_v\le s_v$, and raising $a_v$ and $b_v$ to $s_v$ keeps every remaining inequality and the objective, which is~(i). Conversely, a point of the modified program with finite value satisfies the local bounds, since $\adim_k(K_1;s,s)=s$ for $s\in\{0,1\}$, and it satisfies the omitted inequalities automatically, so the two minima agree.

If $\adim_k(H_v)=\infty$, then every entry of the table of $H_v$ is infinite by monotonicity, the local bounds cannot hold at $v$, and every entry of the table of $\Gamma$ is infinite. Finally, $T$ is read off the tables, because only $K_1$ has $(0,0)$ entry $0$, and the orders $|V(H_v)|$ no longer occur.
\end{proof}

After the reduction, the constraints that remain are easily listed. In part~(a), a pair $u,v$ keeps its constraint only if $D_G(u,v)\setminus\{u,v\}\subseteq T$ and, when $d_G(u,v)\ge3$, also $u,v\in T$; so the remaining constraints involve only the variables of vertices in $T$ and, for $d_G(u,v)\le2$, the variables $a_u,a_v$ or $b_u,b_v$ of vertices outside $T$. In part~(b), a pair constraint remains for the pairs with $C_G(u,v)\setminus\{u,v\}\subseteq T$, the first margin constraint for the vertices $u$ with $V(G)\setminus N_G[u]\subseteq T$, and the second for the vertices $u$ with $N_G(u)\subseteq T$.

\begin{example}\label{ex:p4trivial}
Trivial factors change the program even over a twin-free base graph. Let $P_4$ have vertices $u_0,u_1,u_2,u_3$ in this order, let $H$ be a non-trivial graph and put $\Gamma=P_4\circ(K_1,H,H,K_1)$, so that $T=\{u_0,u_3\}$; we write $s_i,a_i,b_i$ for $s_{u_i},a_{u_i},b_{u_i}$. The pairs $\{u_0,u_1\}$, $\{u_2,u_3\}$ and $\{u_0,u_3\}$ are distinguished in $P_4$ by $u_2$, $u_1$ and $u_1$ respectively, which lie outside $T$, so their constraints are omitted. The pair $\{u_0,u_2\}$ is at distance $2$ and distinguished only by $u_3$ outside it, the adjacent pair $\{u_1,u_2\}$ only by $u_0$ and $u_3$, and the pair $\{u_1,u_3\}$ is at distance $2$ and distinguished only by $u_0$. With $a_i=b_i=s_i$ for $i\in\{0,3\}$, the reduced program of part~(a) therefore minimises $s_0+s_3+\adim_k(H;a_1,b_1)+\adim_k(H;a_2,b_2)$ over $s_0,s_3\in\{0,1\}$ and $0\le a_1,b_1,a_2,b_2\le k$ subject to
\[
  s_0+s_3+b_2 \ge k, \qquad
  s_0+s_3+a_1+a_2 \ge k, \qquad
  s_0+s_3+b_1 \ge k.
\]
For $H=P_3$ and $k=1$ the entries $\adim_1(P_3;a,b)$ at $(a,b)=(0,0),(0,1),(1,0),(1,1)$ are $1,2,2,2$ (Example~\ref{ex:tables}). The choice $s_0=1$, $s_3=0$ and $a_1=b_1=a_2=b_2=0$ is feasible with value $3$, and no smaller value is possible: if $s_0+s_3\ge1$, each copy of $P_3$ still contributes at least $\adim_1(P_3)=1$, while if $s_0=s_3=0$, the constraints force $b_1,b_2\ge1$ and $a_1+a_2\ge1$, so the value is at least $4$. Hence $\dim_1(\Gamma)=3$, whereas the sum $\sum_{v}\adim_1(H_v)=0+1+1+0=2$, which gives $\dim_k$ over a connected twin-free base graph when all factors are non-trivial (Corollary~\ref{cor:twin} below), undercounts it. The same program gives $\dim_2(\Gamma)=6,8,8,4$ for $H=P_3,C_4,K_{1,3},K_2$, and $\dim_3(\Gamma)=\infty$ for these four factors, since each has two vertices $x,y$ with $|C_H(x,y)|=2$.
\end{example}

The values for $k=2$ are checked factor by factor, with $e=s_0+s_3$. In $P_3$ and $K_{1,3}$ two leaves are distinguished only by themselves, so each copy contains all $t\in\{2,3\}$ leaves, which form a $2$-adjacency generator with margins $(\mplus,\mminus)=(0,1)$, or $(1,2)$ with the centre added. The cost is $2t+2$ for $e=2$, and at least $2t+2$ otherwise, because for $e=1$ the inequality $s_0+s_3+a_1+a_2\ge2$ forces a centre into one copy and for $e=0$ the inequalities $b_1,b_2\ge2$ force both centres; this gives $6$ and $8$. In $C_4$ and $K_2$ the pairs with $|C_H(x,y)|=2$ force the whole vertex set into each copy, with margins at least $(2,2)$ and $(1,2)$, so $e=0$ is feasible and the values are $8$ and $4$.

\begin{figure}[ht]
\centering
\resizebox{0.27\linewidth}{!}{%
\begin{tikzpicture}[fig]
  \node[vtx] (t1) at (-2.5,0.55) {};
  \node[vtx] (t2) at (-2.5,-0.55) {};
  \node[vtx] (a) at (-1.3,0) {};
  \node[vtx] (b) at (0,0.6) {};
  \node[vtx] (c) at (0,-0.6) {};
  \node[vtx] (f1) at (1.4,1.0) {};
  \node[vtx] (f2) at (1.4,0) {};
  \node[vtx] (f3) at (1.4,-1.0) {};
  \draw[edge] (t1) -- (t2);
  \draw[edge] (t1) -- (a);
  \draw[edge] (t2) -- (a);
  \draw[edge] (a) -- (b);
  \draw[edge] (b) -- (c);
  \draw[edge] (b) -- (f1);
  \draw[edge] (b) -- (f2);
  \draw[edge] (b) -- (f3);
  \draw[edge] (c) -- (f1);
  \draw[edge] (c) -- (f2);
  \draw[edge] (c) -- (f3);
  \begin{pgfonlayer}{blobs}
    % CLASS true: t1 t2 ; CLASS false: f1 f2 f3
    \node[setC, fit=(t1)(t2), inner sep=5pt, label={[note]below:true twins}] {};
    \node[setB, fit=(f1)(f2)(f3), inner sep=5pt, label={[note]below:false twins}] {};
  \end{pgfonlayer}
\end{tikzpicture}}
\caption{A connected graph with a true-twin class (solid outline), a false-twin class (dashed outline) and three twin-free vertices.}
\label{fig:twins}
\end{figure}
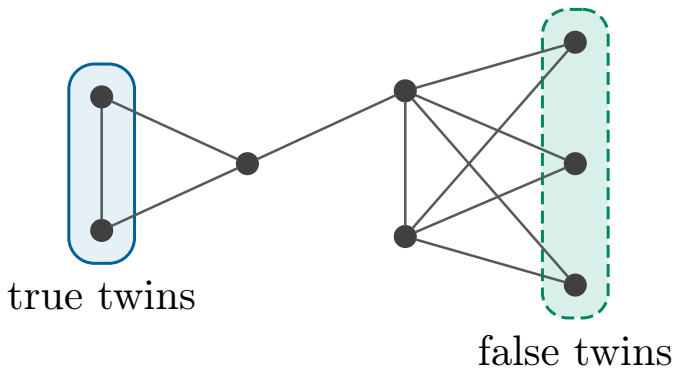

When every factor is non-trivial, the remaining constraints of part~(a) concern only the twin pairs of $G$, and the program splits along the twin classes. Each class then behaves like a single vertex carrying the join, or the disjoint union, of the factors of the class (Figure~\ref{fig:twins}).

% fig_twins.tex -- Lemma lem:twins (c), Corollary cor:twin.

\begin{corollary}\label{cor:twin}
Let $G$ be connected with at least two vertices, and suppose that every factor $H_v$ is non-trivial. Then
\[
\dim_k(\Gamma)=\sum_{u}\adim_k(H_u)+\sum_{Q}\adim_k\Bigl(\sum_{v\in Q}H_v\Bigr)+\sum_{Q'}\adim_k\Bigl(\bigcup_{v\in Q'}H_v\Bigr),
\]
where $u$ runs over the twin-free vertices of $G$, $Q$ over its true-twin classes and $Q'$ over its false-twin classes \textup{(}of size at least two\textup{)}, and $\sum_{v\in Q}H_v$ denotes the join of the factors of $Q$. Explicitly, the term of a true-twin class $Q$ equals
\[
\min_{u_0\in Q}\,\min_{0\le t\le\lfloor k/2\rfloor}\biggl(\adim_k(H_{u_0};t,0)+\sum_{v\in Q\setminus\{u_0\}}\adim_k(H_v;k-t,0)\biggr),
\]
and the term of a false-twin class is given by the same expression with every entry $\adim_k(H;c,0)$ replaced by $\adim_k(H;0,c)$. In particular, if $G$ is twin-free, then $\dim_k(\Gamma)=\sum_{u\in V(G)}\adim_k(H_u)$.
\end{corollary}

\begin{proof}
Since every factor is non-trivial, $T=\emptyset$, and by the preceding corollary a pair $\{u,v\}$ keeps its constraint in the program for $\dim_k(\Gamma)$ only if $D_G(u,v)=\{u,v\}$ and $d_G(u,v)\le2$. By Lemma~\ref{lem:twins} these are exactly the twin pairs: true twins are at distance $1$ and impose $a_u+a_v\ge k$, while false twins are at distance $2$ and impose $b_u+b_v\ge k$. Hence no constraint joins two different parts of the partition of $V(G)$ into twin classes and twin-free vertices, and once every unconstrained variable is set to $0$, as monotonicity allows, the minimum of $\sum_v\adim_k(H_v;a_v,b_v)$ is the sum of independent minima over the parts, also when one of them is infinite. A twin-free vertex $u$ contributes $\adim_k(H_u)$. A true-twin class $Q$ contributes the minimum of $\sum_{v\in Q}\adim_k(H_v;a_v,0)$ subject to $a_u+a_v\ge k$ for distinct $u,v\in Q$, which by Theorem~\ref{thm:join} is the $k$-metric dimension of the join of the factors of $Q$; this join has diameter at most two, so by the diameter-two identity it is also its $k$-adjacency dimension, and the pivot formula gives the displayed minimum. A false-twin class contributes the same minimum with the entries $\adim_k(H_v;0,b_v)=\adim_k(\overline{H_v};b_v,0)$, that is, the $k$-adjacency dimension of the join of the complements of its factors, which is the complement of their disjoint union and so has the same $k$-adjacency dimension, since complementation does not change the sets $C_H(x,y)$. When $G$ is twin-free, only singletons occur.
\end{proof}

The twin-free case of the preceding corollary is~\cite[Corollary~14(i)]{EYR16lex}, stated there for the values of $k$ for which a $k$-metric generator exists. For $k=2$ and equal factors, the contributions of the twin classes are treated case by case in~\cite[Theorems~3.82--3.96]{EM16thesis}.

\begin{remark}\label{rem:k1}
Let $k=1$, let $G$ be connected with at least two vertices, and let every factor equal a non-trivial graph $H$; we write $\dim$ and $\adim$ for $\dim_1$ and $\adim_1$, and recover the formula of Jannesari and Omoomi~\cite{JO12}. Put $d=\adim(H)$, which is finite because $V(H)$ is a $1$-adjacency generator ($x\in C_H(x,y)$ for all distinct $x,y$), and $\varepsilon^+=\adim_1(H;1,0)-d$, $\varepsilon^-=\adim_1(H;0,1)-d$. Since $|V(H)|-\Delta(H)\ge1$ and $\delta(H)\ge0$, Proposition~\ref{prop:step} with $a=b=0$ gives $\varepsilon^\pm\in\{0,1\}$. Moreover $\varepsilon^+=1$ exactly when every $1$-adjacency basis $S$ of $H$ has $\mplus_H(S)=0$, that is, lies in $N_H(x)$ for some vertex $x$ (necessarily $x\notin S$); and $\varepsilon^-=1$ exactly when every $1$-adjacency basis $S$ of $H$ has a vertex $y$ with $S\cap N_H[y]=\emptyset$, that is, when $\adim(H)$ is smaller than the locating-domination number of $H$. In the explicit expressions of Corollary~\ref{cor:twin} with $k=1$ only $t=0$ occurs, so a true-twin class $Q$ of $G$ contributes $d+(|Q|-1)\adim_1(H;1,0)=d+(|Q|-1)(d+\varepsilon^+)$, and a false-twin class $Q'$ contributes $d+(|Q'|-1)(d+\varepsilon^-)$. Each twin-free vertex contributes $d$, so with $n=|V(G)|$
\[
\dim(G\circ H)=nd+\varepsilon^+\sum_{Q}(|Q|-1)+\varepsilon^-\sum_{Q'}(|Q'|-1),
\]
where $Q$ and $Q'$ run over the true-twin and false-twin classes of $G$.
\end{remark}

Recall that the \emph{corona product} $G\odot\cH$~\cite{EYR16cor} is formed from $G$ and disjoint copies of the graphs $H_v$ ($v\in V(G)$) by joining each $v\in V(G)$ to every vertex of $H_v$, and is written $G\odot H$ when all factors equal $H$. Realising a corona product as a lexicographic product recovers its $k$-metric dimension from the reduced program.

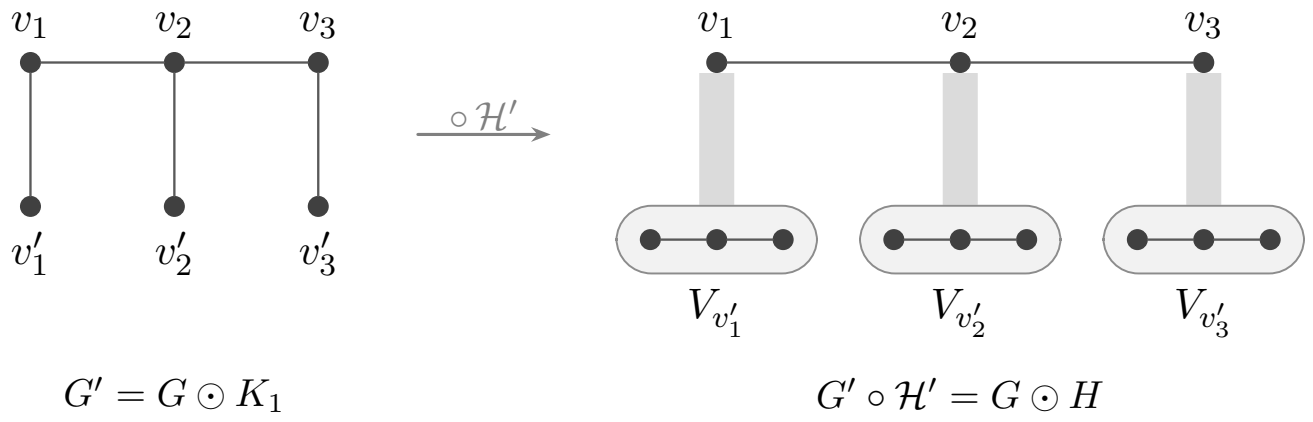
\begin{figure}[ht]
\centering
\resizebox{0.52\linewidth}{!}{%
\begin{tikzpicture}[fig]
  % Q = G (.) K_1
  \node[vtx, label=above:$v_1$] (Q1) at (0,0) {};
  \node[vtx, label=above:$v_2$] (Q2) at (1.3,0) {};
  \node[vtx, label=above:$v_3$] (Q3) at (2.6,0) {};
  \node[vtx, label=below:$v_1'$] (Q1p) at (0,-1.3) {};
  \node[vtx, label=below:$v_2'$] (Q2p) at (1.3,-1.3) {};
  \node[vtx, label=below:$v_3'$] (Q3p) at (2.6,-1.3) {};
  \draw[edge] (Q1) -- (Q2);
  \draw[edge] (Q2) -- (Q3);
  \draw[edge] (Q1) -- (Q1p);
  \draw[edge] (Q2) -- (Q2p);
  \draw[edge] (Q3) -- (Q3p);
  \node[note] at (1.3,-3.0) {$G'=G\odot K_1$};
  \draw[-{Stealth[length=5pt]}, black!50, line width=0.8pt] (3.5,-0.65) -- node[note, above] {$\circ\,\cH'$} (4.7,-0.65);
  % Q o H' = G (.) H
  \node[vtx, label=above:$v_1$] (R1) at (6.2,0) {};
  \node[vtx, label=above:$v_2$] (R2) at (8.4,0) {};
  \node[vtx, label=above:$v_3$] (R3) at (10.6,0) {};
  \draw[edge] (R1) -- (R2);
  \draw[edge] (R2) -- (R3);
  \node[vtx] (H11) at (5.6,-1.6) {};
  \node[vtx] (H12) at (6.2,-1.6) {};
  \node[vtx] (H13) at (6.8,-1.6) {};
  \node[vtx] (H21) at (7.8,-1.6) {};
  \node[vtx] (H22) at (8.4,-1.6) {};
  \node[vtx] (H23) at (9.0,-1.6) {};
  \node[vtx] (H31) at (10.0,-1.6) {};
  \node[vtx] (H32) at (10.6,-1.6) {};
  \node[vtx] (H33) at (11.2,-1.6) {};
  \draw[edge] (H11) -- (H12);
  \draw[edge] (H12) -- (H13);
  \draw[edge] (H21) -- (H22);
  \draw[edge] (H22) -- (H23);
  \draw[edge] (H31) -- (H32);
  \draw[edge] (H32) -- (H33);
  \begin{pgfonlayer}{blobs}
    \node[blob, fit=(H11)(H12)(H13), inner sep=6pt, label=below:$V_{v_1'}$] (B1) {};
    \node[blob, fit=(H21)(H22)(H23), inner sep=6pt, label=below:$V_{v_2'}$] (B2) {};
    \node[blob, fit=(H31)(H32)(H33), inner sep=6pt, label=below:$V_{v_3'}$] (B3) {};
  \end{pgfonlayer}
  \begin{pgfonlayer}{bg}
    \draw[band] (R1) -- (B1);
    \draw[band] (R2) -- (B2);
    \draw[band] (R3) -- (B3);
  \end{pgfonlayer}
  \node[note] at (8.4,-3.0) {$G'\circ\cH'=G\odot H$};
\end{tikzpicture}}
\caption{The corona $P_3\odot P_3$ (right) as a lexicographic product over the graph $G^\prime$ (left).}
\label{fig:corona}
\end{figure}

\begin{remark}\label{rem:corona}
Let $G$ be connected with $n\ge2$ vertices and let every $H_v$ be non-trivial. Then
\[
\dim_k(G\odot\cH)=\sum_{v\in V(G)}\adim_k(H_v),
\]
and in particular $\dim_k(G\odot H)=n\,\adim_k(H)$ for every non-trivial graph $H$. This is~\cite[Theorem~21]{EMYRV16} (see also~\cite[Theorem~3.97]{EM16thesis}); here it follows from the reduced program. Let $G'$ be the graph obtained from $G$ by attaching a pendant vertex $v'$ to each $v\in V(G)$. Then $G\odot\cH\cong G'\circ\cH'$, where $\cH'$ assigns $K_1$ to every $v\in V(G)$ and $H_v$ to every $v'$, the graph $G'$ is connected of order $2n\ge4$, and $T=V(G)$. Every path from $u'$ to another vertex passes through $u$, so $d_{G'}(u',v)=d_G(u,v)+1$ and $d_{G'}(u',v')=d_G(u,v)+2$ for distinct $u,v\in V(G)$. Hence every constraint contains $s_{w}$ for some $w\notin T$: a pair $\{v,v'\}$ is distinguished by $u'$ for any $u\ne v$ (at distances $d_G(u,v)+1$ and $d_G(u,v)+2$); a pair $\{u,v\}$ of vertices of $G$ by $u'$ (at distances $1$ and $d_G(u,v)+1\ge2$); a pair $\{u,v'\}$ with $u\ne v$ by $u'$ (at distances $1$ and $d_G(u,v)+2\ge3$); and a pair $\{u',v'\}$ is at distance $d_G(u,v)+2\ge3$, so that $\lambda_{u'v'}=s_{u'}+s_{v'}$. The reduced program therefore has no constraints, and by monotonicity its optimum is attained at $s_v=0$ for $v\in V(G)$ and $a_{v'}=b_{v'}=0$, which gives $\sum_{v}\adim_k(H_v)$ (Figure~\ref{fig:corona}).
\end{remark}

% fig_corona.tex -- proof of Corollary cor:corona. G = P_3 = v1 v2 v3, H = P_3 (h1 h2 h3).

\section{Computation along the modular decomposition}\label{sec:table}

Since the $k$-adjacency table of a lexicographic product depends only on the quotient and the tables of the factors, it can be computed by dynamic programming bottom-up along the modular decomposition of a graph. The quotients $K_2$ and $\overline{K_2}$ give closed rules for joins and disjoint unions, prime quotients without trivial factors give constant tables, and $K_3$ and $K_{1,3}$ show why the whole table, not only its first row, is carried along.

\begin{corollary}\label{cor:rules}
Let $A,B$ be integers with $0\le A,B\le k$.
\begin{enumerate}
\item[\textup{(a)}] If $H_1$ and $H_2$ are non-trivial graphs, then
\[
  \adim_k(H_1+H_2;A,B) = \min_{\substack{a_1+a_2\ge k\\ A\le a_1,a_2\le k}} \bigl(\adim_k(H_1;a_1,0)+\adim_k(H_2;a_2,0)\bigr),
\]
which does not depend on $B$.
\item[\textup{(b)}] If $H$ is a non-trivial graph, then
\[
  \adim_k(K_1+H;A,B) =
  \begin{cases}
    \min\{\adim_k(H;k,B),1+\adim_k(H;k-1,\max\{0,B-1\})\} & (A=0),\\
    1+\adim_k(H;\max\{1,k-1\},\max\{0,B-1\}) & (A=1),\\
    \infty & (A\ge 2).
  \end{cases}
\]
\item[\textup{(c)}] If $H_1$ and $H_2$ are non-trivial graphs, then
\[
  \adim_k(H_1\cup H_2;A,B) = \min_{\substack{b_1+b_2\ge k\\ B\le b_1,b_2\le k}} \bigl(\adim_k(H_1;0,b_1)+\adim_k(H_2;0,b_2)\bigr),
\]
which does not depend on $A$.
\item[\textup{(d)}] If $H$ is a non-trivial graph, then
\[
  \adim_k(K_1\cup H;A,B) =
  \begin{cases}
    \min\{\adim_k(H;A,k),1+\adim_k(H;\max\{0,A-1\},k-1)\} & (B=0),\\
    1+\adim_k(H;\max\{0,A-1\},\max\{1,k-1\}) & (B=1),\\
    \infty & (B\ge 2).
  \end{cases}
\]
\end{enumerate}
\end{corollary}

\begin{proof}
Write $H_1+H_2=K_2\circ(H_1,H_2)$ with $V(K_2)=\{1,2\}$. Since $C_{K_2}(1,2)=\{1,2\}$, $N_{K_2}[i]=\{1,2\}$ and $N_{K_2}(i)=\{3-i\}$, the pair and margin constraints of Theorem~\ref{thm:program}(b) read
\[
a_1+a_2\ge k,\qquad a_i\ge A,\qquad b_i+s_{3-i}\ge B\qquad(i=1,2).
\]
In~(a) we have $T=\emptyset$, so the reduction of Corollary~\ref{thm:reduced} drops both inequalities $b_i+s_{3-i}\ge B$ and sets $s_i=\adim_k(H_i;a_i,b_i)$; by monotonicity we may take $b_1=b_2=0$, which gives~(a), and for fixed $a_1$ the least admissible $a_2$ is $\max\{A,k-a_1\}\le k$, so the minimum is over $a_1$ alone.

In~(b) we have $H_1=K_1$ and $T=\{1\}$, so the reduction sets $a_1=b_1=s_1\in\{0,1\}$ and $s_2=\adim_k(H;a_2,b_2)$ and drops $b_1+s_2\ge B$, leaving
\[
s_1\ge A,\qquad a_2\ge\max\{A,k-s_1\},\qquad b_2\ge\max\{0,B-s_1\}.
\]
Both lower bounds lie in $\{0,\dots,k\}$, so by monotonicity an admissible value of $s_1$ costs $s_1+\adim_k(H;\max\{A,k-s_1\},\max\{0,B-s_1\})$; both values are admissible when $A=0$, only $s_1=1$ when $A=1$, and none when $A\ge2$, which gives~(b).

Finally, the complement of $H_1\cup H_2$ is $\overline{H_1}+\overline{H_2}$, and complementation transposes the table, so $\adim_k(H_1\cup H_2;A,B)=\adim_k(\overline{H_1}+\overline{H_2};B,A)$; applying (a) and (b) to the complements, with $\overline{K_1}=K_1$, and transposing back gives (c) and (d).
\end{proof}

At the opposite extreme from $K_2$ and $\overline{K_2}$, all constraints of the reduced program disappear.

\begin{proposition}\label{prop:constant}
Let $G$ be a twin-free graph with no dominating vertex and no isolated vertex, and let $\cH=(H_v)_{v\in V(G)}$ be a family of non-trivial graphs. Then for all $0\le A,B\le k$,
\[
  \adim_k(G\circ\cH;A,B) = \sum_{v\in V(G)} \adim_k(H_v).
\]
\end{proposition}

\begin{proof}
If $\adim_k(H_v)=\infty$ for some $v$, both sides are $\infty$ by the reduction. Otherwise $T=\emptyset$, and each hypothesis on $G$ removes one family of constraints of the reduced program. Since $G$ is twin-free, every pair of distinct vertices $u,v$ has a third vertex in $C_G(u,v)$, namely one in $(N_G(u)\setminus\{v\})\symdiff(N_G(v)\setminus\{u\})$, so no pair constraint remains; since $G$ has no dominating vertex, every $u$ has a vertex $w\notin N_G[u]$, so the first margin constraint never remains; and since $G$ has no isolated vertex, every $u$ has a neighbour, so the second never remains. The reduced program is therefore unconstrained over $(a_v,b_v)\in\{0,\dots,k\}^2$, and by monotonicity its minimum is attained at $a_v=b_v=0$, where it equals $\sum_v\adim_k(H_v)$.
\end{proof}

For connected $G$ with at least two vertices and non-trivial factors, the entry $(A,B)=(0,0)$ equals the value $\dim_k(G\circ\cH)=\sum_{v\in V(G)}\adim_k(H_v)$ given by \cite[Corollary~14(i)]{EYR16lex} for every such twin-free $G$ and every $k$ for which a $k$-metric generator exists, in agreement with the twin-class formula. Every prime graph satisfies the hypotheses of the proposition, since a twin pair, or all vertices but a dominating or an isolated one, would form a non-trivial module; as every graph on three vertices has a module of two vertices, every prime graph has at least four vertices. When some factors equal $K_1$ the table need not be constant: for $G=P_4$ with vertices $1,2,3,4$ in this order, all factors $K_1$ and $k=2$, the set $\{1,2,3\}$ is a $2$-adjacency generator of $P_4$, whereas the entry at $(0,2)$ needs all four vertices, because the closed neighbourhoods $\{1,2\}$ and $\{3,4\}$ of the end-vertices are disjoint. In general the reduced program searches over $2$ choices for each vertex of $T$ and $(k+1)^2$ choices for each other vertex.

\begin{remark}\label{rem:notclosed}
Neither $\adim_k$ nor the single row $(\adim_k(\cdot;a,0))_{0\le a\le k}$, which suffices for joins of non-trivial graphs, determines the corresponding quantities of a disjoint union, as the graphs $K_3$ and $K_{1,3}$ at $k=1$ show (Figure~\ref{fig:k3k13}). In $K_3$, a $1$-adjacency basis consists of two vertices, and the third vertex is adjacent to both, so every $2$-element subset $S$ has $\mplus_{K_3}(S)=0$ and $\mminus_{K_3}(S)=2$, whereas $\mplus_{K_3}(V(K_3))=1$; hence $(\adim_1(K_3;0,0),\,\adim_1(K_3;1,0),\,\adim_1(K_3;0,1))=(2,3,2)$. In $K_{1,3}$, the three leaves are pairwise false twins with $C_{K_{1,3}}(\ell_i,\ell_j)=\{\ell_i,\ell_j\}$, so every $1$-adjacency generator contains at least two leaves, and any two leaves suffice; for a set $S$ of two leaves, however, the centre is adjacent to both vertices of $S$, so $\mplus_{K_{1,3}}(S)=0$, while the third leaf $\ell$ satisfies $N[\ell]\cap S=\emptyset$, so $\mminus_{K_{1,3}}(S)=0$, and adding the centre achieves both bounds; thus $(\adim_1(K_{1,3};0,0),\,\adim_1(K_{1,3};1,0),\,\adim_1(K_{1,3};0,1))=(2,3,3)$. The graphs $K_3$ and $K_{1,3}$ therefore share the row $(\adim_1(\cdot;0,0),\,\adim_1(\cdot;1,0))=(2,3)$, yet Corollary~\ref{cor:rules}(c) gives
\[
  \adim_1(K_3\cup K_{1,3}) = \min\{2+3,\,2+2\} = 4
  \qquad\text{and}\qquad
  \adim_1(K_{1,3}\cup K_{1,3}) = \min\{3+2,\,2+3\} = 5.
\]
Consequently, already for $k=1$, neither $\adim_k$ nor the row $(\adim_k(\cdot;a,0))_{0\le a\le k}$ of the parts determines $\adim_k$ (or that row) of a disjoint union, whereas the whole $k$-adjacency table does, by Corollary~\ref{thm:reduced}.
\end{remark}

% fig_k3k13.tex -- Remark rem:notclosed. K_3 on {a,b,c}, S={a,b}; K_{1,3} with centre e, leaves l1,l2,l3, S={l1,l2}.
\begin{figure}[ht]
\centering
\resizebox{0.34\linewidth}{!}{%
\begin{tikzpicture}[fig]
  % K_3
  \node[svtx] (Ka) at (0,0) {};
  \node[svtx] (Kb) at (1.6,0) {};
  \node[vtx, label=above:$c$] (Kc) at (0.8,1.3) {};
  \draw[edge] (Ka) -- (Kb);
  \draw[edge] (Ka) -- (Kc);
  \draw[edge] (Kb) -- (Kc);
  \hl{Kc}
  \node[note] at (0.8,-0.95) {$K_3$};
  % K_{1,3}
  \node[vtx, label=above:$c$] (Se) at (5.6,0.6) {};
  \node[svtx] (Sl1) at (4.5,0) {};
  \node[svtx] (Sl2) at (5.6,-0.4) {};
  \node[vtx, label=right:$\ell$] (Sl3) at (6.7,0) {};
  \draw[edge] (Se) -- (Sl1);
  \draw[edge] (Se) -- (Sl2);
  \draw[edge] (Se) -- (Sl3);
  \hl{Se}\hlB{Sl3}
  \node[note] at (5.6,-0.95) {$K_{1,3}$};
  % the table rows (a,b) -> adim_1(.;a,b)
  \node[note, anchor=north] at (3.3,-1.45) {%
    \begin{tabular}{l|ccc}
      $(a,b)$ & $(0,0)$ & $(1,0)$ & $(0,1)$\\\hline
      $\adim_1(K_3;a,b)$ & $2$ & $3$ & $2$\\
      $\adim_1(K_{1,3};a,b)$ & $2$ & $3$ & $3$
    \end{tabular}};
\end{tikzpicture}}
\caption{The graphs $K_3$ and $K_{1,3}$ with a $1$-adjacency basis (ringed).}
\label{fig:k3k13}
\end{figure}

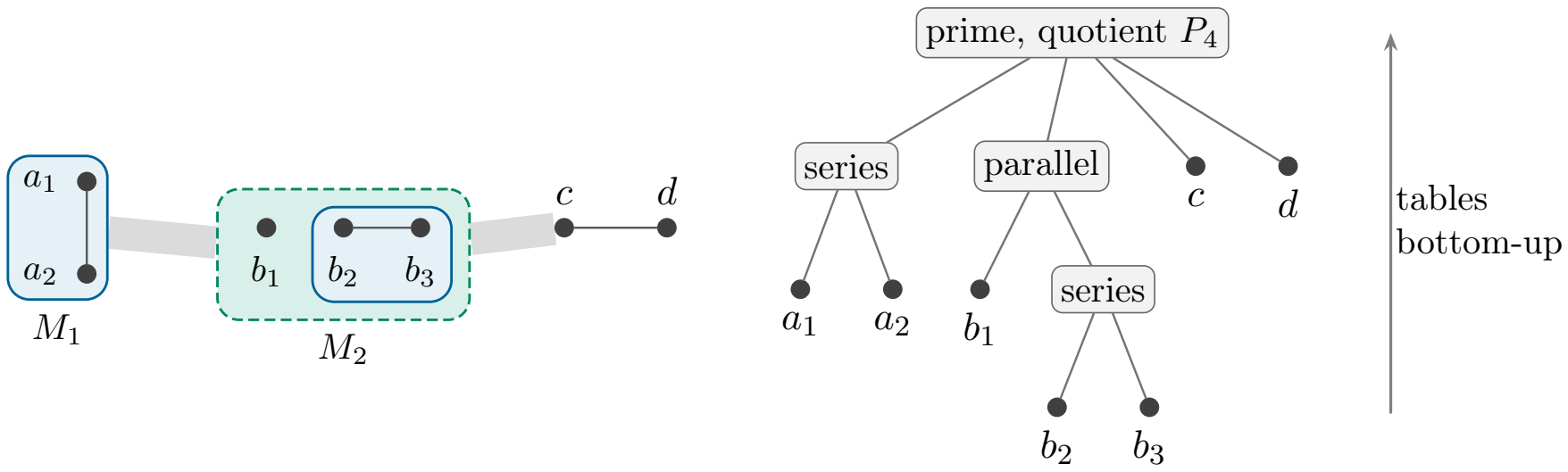
\begin{figure}[ht]
\centering
\resizebox{0.7\linewidth}{!}{%
\begin{tikzpicture}[fig]
  \node[vtx] (a1) at (0,0.45) {};
  \node[vtx] (a2) at (0,-0.45) {};
  \node[note, left=4pt of a1] (la1) {$a_1$};
  \node[note, left=4pt of a2] (la2) {$a_2$};
  \node[vtx] (b1) at (1.75,0) {};
  \node[vtx] (b2) at (2.5,0) {};
  \node[vtx] (b3) at (3.25,0) {};
  \node[note, below=4pt of b1] (lb1) {$b_1$};
  \node[note, below=4pt of b2] (lb2) {$b_2$};
  \node[note, below=4pt of b3] (lb3) {$b_3$};
  \node[vtx, label=above:$c$] (c) at (4.65,0) {};
  \node[vtx, label=above:$d$] (d) at (5.65,0) {};
  \draw[edge] (a1) -- (a2);
  \draw[edge] (b2) -- (b3);
  \draw[edge] (c) -- (d);
  \begin{pgfonlayer}{blobs}
    \node[setC, fit=(a1)(a2)(la1)(la2), inner sep=3pt, label={[note]below:$M_1$}] (M1) {};
    \node[setB, fit=(b1)(b2)(b3)(lb1)(lb2)(lb3), inner sep=8pt, label={[note]below:$M_2$}] (M2) {};
    \node[setC, fit=(b2)(b3)(lb2)(lb3), inner sep=3pt] (M2s) {};
  \end{pgfonlayer}
  \begin{pgfonlayer}{bg}
    \draw[band] (M1) -- (M2);
    \draw[band] (M2) -- (c);
  \end{pgfonlayer}
  % decomposition tree
  \begin{scope}[xshift=7.4cm]
    \node[tnode] (Troot) at (2.2,1.9) {prime, quotient $P_4$};
    \node[tnode] (TM1) at (0,0.6) {series};
    \node[tnode] (TM2) at (1.9,0.6) {parallel};
    \node[vtx, label=below:$c$] (Tc) at (3.4,0.6) {};
    \node[vtx, label=below:$d$] (Td) at (4.3,0.6) {};
    \node[vtx, label=below:$a_1$] (Ta1) at (-0.45,-0.6) {};
    \node[vtx, label=below:$a_2$] (Ta2) at (0.45,-0.6) {};
    \node[vtx, label=below:$b_1$] (Tb1) at (1.3,-0.6) {};
    \node[tnode] (TS2) at (2.5,-0.6) {series};
    \node[vtx, label=below:$b_2$] (Tb2) at (2.05,-1.75) {};
    \node[vtx, label=below:$b_3$] (Tb3) at (2.95,-1.75) {};
    \draw[tedge] (Troot) -- (TM1);
    \draw[tedge] (Troot) -- (TM2);
    \draw[tedge] (Troot) -- (Tc);
    \draw[tedge] (Troot) -- (Td);
    \draw[tedge] (TM1) -- (Ta1);
    \draw[tedge] (TM1) -- (Ta2);
    \draw[tedge] (TM2) -- (Tb1);
    \draw[tedge] (TM2) -- (TS2);
    \draw[tedge] (TS2) -- (Tb2);
    \draw[tedge] (TS2) -- (Tb3);
    \draw[-{Stealth[length=5pt]}, black!50, line width=0.8pt] (5.3,-1.8) -- node[note, right, align=left, text=black] {tables\\bottom-up} (5.3,1.9);
  \end{scope}
\end{tikzpicture}}
\caption{A graph whose prime quotient is $P_4$ (left) and its modular decomposition tree (right).}
\label{fig:moddec}
\end{figure}

\begin{remark}\label{rem:algorithm}
By Corollary~\ref{thm:reduced}, the $k$-adjacency table of a graph $\Gamma$ with $n$ vertices and $m$ edges can be evaluated bottom-up along its modular decomposition~\cite{Gallai67} (Figure~\ref{fig:moddec}), as in Algorithm~\ref{alg:table}. (For $\dim_k(\Gamma)$ on a connected graph we may assume $n\ge 2$ and $k\le n$, since $\dim_k(K_1)=0$ and no $k$-metric generator exists when $n\ge2$ and $k>n$.) The decomposition tree can be built in $O(n+m)$ time~\cite{MS99}, and for cographs the cotree as well~\cite{CPS85}. Each internal node with $r$ children is the lexicographic product of its quotient, which is complete (series node), edgeless (parallel node) or prime, with the graphs of its children. Leaves carry the table of $K_1$. A series or parallel node is evaluated in $r-1$ binary steps: a step joining or uniting two single vertices gives the table of $K_2$ or of $\overline{K_2}$ (Example~\ref{ex:tables}), and the other steps use Corollary~\ref{cor:rules}: when both parts are non-trivial, the minimum in part~(a) is a minimum over $a_1$ alone, which gives the table of a join, and after transposition that of a disjoint union, in $O(k^2)$ time, while steps involving $K_1$ take $O(1)$ time per entry. Since the numbers $r-1$ sum to $n-1$ over all internal nodes, the leaves, series and parallel nodes take $O(nk^2)$ time together. When $\Gamma$ is a connected cograph on $n\ge2$ vertices, the root is a series node, so $\diam(\Gamma)\le2$ and $\dim_k(\Gamma)=\adim_k(\Gamma)$ by~\eqref{lem:diam2}, which gives an $O(n+m+nk^2)$ algorithm; this recovers~\cite{ELW15} for $k=1$ and~\cite{VW19} for $k=2$, and gives nothing new for $k\ge3$, because only $k\le2$ matters on cographs: a deepest internal node of the cotree has only leaves as children, these leaves are twins in the whole graph because every vertex outside a module sees all or none of it, and twins $u,v$ satisfy $D_\Gamma(u,v)=\{u,v\}$ by Lemma~\ref{lem:twins}(a), so a connected cograph on at least two vertices has no $k$-metric generator for $k\ge3$ (compare~\cite{EMRVY15}). Series and parallel nodes are stored by their type and number of children; only the prime quotients are stored as adjacency matrices, obtained by choosing one vertex of each child and looking up the edges between these representatives. Since the prime nodes have fewer than $2n$ children together and each of their matrices has at most $\operatorname{mw}(\Gamma)$ rows, there are fewer than $\operatorname{mw}(\Gamma)\,n$ pairs of representatives; we place each pair in a bucket at one of its endpoints and, for each vertex in turn, mark its neighbours in a Boolean array, answer its bucket and clear the marks, which takes $O(n+m+\operatorname{mw}(\Gamma)\,n)$ time in total. At a prime node with $r$ children the reduced program ranges over at most $(k+1)^{2r}$ assignments, of which only those with finite entries $\adim_k(H_v;a_v,b_v)$ are kept (if a child has no finite entry, the whole table is infinite by Corollary~\ref{thm:reduced}). Enumerating them so that consecutive assignments differ at one child (one update per assignment) and maintaining the sums $\sum_{w\in X_{uv}}s_w$, the number of violated inequalities~\eqref{eq:pair} and the $2r$ left-hand sides of~\eqref{eq:margin} costs $O(r^2)$ per update. Each assignment satisfying~\eqref{eq:pair} yields its largest feasible $(A,B)$ in $O(r)$ time; we cap both coordinates at $k$, record the least value attained at each pair (initialising all other entries to $\infty$), and obtain the table by two-dimensional suffix minima in $O(k^2)$ time. At a prime root, Theorem~\ref{thm:program}(a) is evaluated by the same enumeration after the distances in the quotient are computed. Every prime node has at least four children, so there are at most $(n-1)/3$ of them, and for a connected graph of modular width $\operatorname{mw}(\Gamma)$~\cite{Gajarsky13modular} (the largest number of children of a prime node, or $0$ if there is none) the total running time is $O\bigl(\operatorname{mw}(\Gamma)^2(k+1)^{2\operatorname{mw}(\Gamma)}n+k^2n+m\bigr)$ on a word RAM with $\Theta(\log n)$-bit words. For $k=1$ this dynamic programming along the modular decomposition is that of Belmonte, Fomin, Golovach and Ramanujan~\cite{BFGR17} and, on cographs, that of Epstein, Levin and Woeginger~\cite{ELW15}, and for $k=2$ on cographs that of Vietz and Wanke~\cite{VW19}; the new ingredient is Corollary~\ref{thm:reduced}, which holds for every $k$ and every quotient.
\end{remark}

\begin{algorithm}[ht]
\caption{The $k$-adjacency table and the $k$-metric dimension along the modular decomposition}\label{alg:table}
\begin{algorithmic}[1]
\Require a graph $\Gamma$ and an integer $k\ge1$
\Ensure the $k$-adjacency table $\tau(\Gamma)=(\adim_k(\Gamma;A,B))_{0\le A,B\le k}$, and $\dim_k(\Gamma)$ when $\Gamma$ is connected with at least two vertices
\State compute the modular decomposition tree $\mathcal{T}$ of $\Gamma$
\ForAll{nodes $x$ of $\mathcal{T}$, children before parents}
  \If{$x$ is a leaf}
    \State $\tau(x)\gets$ the table of $K_1$ \Comment{Lemma~\ref{lem:basic}(c)}
  \ElsIf{$x$ is a series or a parallel node with children $y_1,\dots,y_r$}
    \State $\tau\gets\tau(y_1)$
    \For{$i=2,\dots,r$}
      \State $\tau\gets$ the table of the join (series) or of the disjoint union (parallel) of two graphs with tables $\tau$ and $\tau(y_i)$ \Comment{Corollaries~\ref{thm:reduced} and~\ref{cor:rules}}
    \EndFor
    \State $\tau(x)\gets\tau$
  \Else \Comment{$x$ is a prime node with quotient $Q$ and children $y_1,\dots,y_r$}
    \State $\tau(x)\gets$ the optima of the reduced programs of Theorem~\ref{thm:program}(b) for $G=Q$ and the factor tables $\tau(y_1),\dots,\tau(y_r)$, for all $0\le A,B\le k$ \Comment{Corollary~\ref{thm:reduced}}
  \EndIf
\EndFor
\State $\tau(\Gamma)\gets\tau(\text{root})$
\If{$\Gamma$ is connected with at least two vertices}
  \If{the root is a series node}
    \State $\dim_k(\Gamma)\gets\adim_k(\Gamma;0,0)$ \Comment{$\diam(\Gamma)\le2$}
  \Else
    \State $\dim_k(\Gamma)\gets$ the optimum of the reduced program of Theorem~\ref{thm:program}(a) for the quotient $Q$ of the prime root and the tables of its children
  \EndIf
\EndIf
\end{algorithmic}
\end{algorithm}

% fig_moddec.tex -- Remark rem:algorithm, Corollary cor:tables.
% Graph on a1 a2 | b1 b2 b3 | c | d ; tree nodes are named T*, tree edges use style tedge (not graph edges).

\section{A conjecture on joins with a single vertex}\label{sec:single}

Recall the conjecture of Estrada-Moreno, Ram\'{\i}rez-Cruz and Rodr\'{\i}guez-Vel\'azquez \cite[Conjecture~42]{ERR16}: $\adim_k(K_1+H)\le\adim_k(H)+k$ for every non-trivial graph $H$ and every $k\ge 1$ for which $K_1+H$ has a $k$-adjacency generator, proved by them for $k\le 2$ and under additional structural hypotheses \cite[Proposition~37, Theorem~38 and Proposition~41]{ERR16}. We prove it for every $k\le 3$, disprove it for every $k\ge 4$ with arbitrarily large excess, and determine the order of growth of the excess as a function of $\adim_k(H)$. The case $k\le 3$ follows from the bound on the increments along the row $\adim_k(H;\cdot,0)$ of the table given by the step bound, whereas the counterexamples come from graphs $H$ in which the sets $V(H)\setminus N_H(x)$ of certain vertices $x$ have exactly $k-1$ elements and cover $V(H)$, which forces every $k$-adjacency generator of $K_1+H$ to be the whole vertex set.

Throughout this section, $z$ denotes the dominating vertex of $K_1+H$. Since $z$ is adjacent to every vertex of $H$, the sets of vertices distinguishing two vertices of $K_1+H$ by adjacency are
\begin{equation}\label{eq:joinC}
\begin{aligned}
C_{K_1+H}(x,y)&=C_H(x,y) &&\text{for all distinct } x,y\in V(H),\\
C_{K_1+H}(z,x)&=\{z\}\cup(V(H)\setminus N_H(x)) &&\text{for every } x\in V(H).
\end{aligned}
\end{equation}

\begin{theorem}\label{thm:small}
For every graph $H$ and every integer $k\in\{1,2,3\}$ such that $K_1+H$ has a $k$-adjacency generator,
\[
\adim_k(K_1+H) \le \adim_k(H) + k.
\]
\end{theorem}

\begin{proof}
Put $g(a)=\adim_k(H;a,0)$ for $0\le a\le k$. Since $K_1+H$ has diameter at most two, the diameter-two identity and Corollary~\ref{cor:pivot} give
\[
\adim_k(K_1+H)=\min\{g(k),\,1+g(k-1)\}.
\]
The left-hand side is finite by hypothesis, so $g(k-1)$ is finite, because $g$ is non-decreasing. For $0\le a\le k-2$ we have $2a\le2k-4<k$ because $k\le3$, so Proposition~\ref{prop:step}(a) gives $g(a+1)\le g(a)+1$, and telescoping these increments (an empty sum when $k=1$) yields $g(k-1)\le g(0)+k-1$. Hence $\adim_k(K_1+H)\le1+g(k-1)\le\adim_k(H)+k$.
\end{proof}

For $k=2$, equality in this bound is attained \cite[Theorems~39 and~40]{ERR16}, and for $k=1$ the graphs attaining it are characterised in~\cite{JO12} (see also~\cite[Proposition~37]{ERR16}).

We first expected the conjecture to hold for every $k$, but the argument just given stops exactly at $k=4$: once $k\ge4$, the threshold $k-1$ outstrips the range $2a<k$ in which the step bound controls the increments. It is tempting to regard this as a weakness of the argument. It is not, for the conjecture fails by an arbitrarily large margin.

\begin{theorem}\label{thm:counter}
Let $k\ge 4$ and $r\ge k$ be integers, and let $H_{k,r}$ be the graph with vertex set $\{1,\dots,r\}\times\{0,1,\dots,k-2\}$ in which two vertices $(i,c)$ and $(j,c')$ are adjacent if and only if $i\ne j$ and either $c\ne c'$ or $c=c'=0$. Then $K_1+H_{k,r}$ has a $k$-adjacency generator,
\[
\adim_k(K_1+H_{k,r}) = r(k-1)+1, \qquad\text{and}\qquad \adim_k(H_{k,r}) \le r(k-2).
\]
Consequently, $\adim_k(K_1+H_{k,r})-\adim_k(H_{k,r})\ge r+1\ge k+1$, and for every integer $\ell\ge 0$ there is a graph $H$ such that $K_1+H$ has a $k$-adjacency generator and $\adim_k(K_1+H)\ge\adim_k(H)+k+\ell$.
\end{theorem}

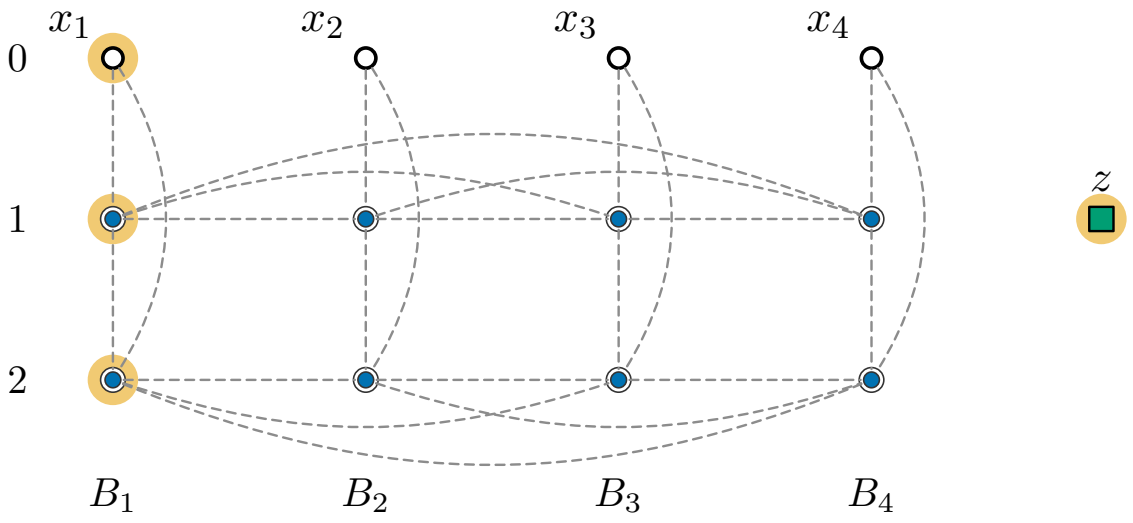
\begin{figure}[ht]
\centering
\resizebox{0.45\linewidth}{!}{%
\begin{tikzpicture}[fig]
  \node[mvtx, label={above left:$x_1$}] (V1s) at (0.0,2.8) {};
  \node[svtx] (V11) at (0.0,1.4) {};
  \node[svtx] (V12) at (0.0,0.0) {};
  \node[mvtx, label={above left:$x_2$}] (V2s) at (2.2,2.8) {};
  \node[svtx] (V21) at (2.2,1.4) {};
  \node[svtx] (V22) at (2.2,0.0) {};
  \node[mvtx, label={above left:$x_3$}] (V3s) at (4.4,2.8) {};
  \node[svtx] (V31) at (4.4,1.4) {};
  \node[svtx] (V32) at (4.4,0.0) {};
  \node[mvtx, label={above left:$x_4$}] (V4s) at (6.6,2.8) {};
  \node[svtx] (V41) at (6.6,1.4) {};
  \node[svtx] (V42) at (6.6,0.0) {};
  % column cliques B_i
  \draw[nedge] (V1s) -- (V11);
  \draw[nedge] (V11) -- (V12);
  \draw[nedge] (V1s) to[bend left=32] (V12);
  \draw[nedge] (V2s) -- (V21);
  \draw[nedge] (V21) -- (V22);
  \draw[nedge] (V2s) to[bend left=32] (V22);
  \draw[nedge] (V3s) -- (V31);
  \draw[nedge] (V31) -- (V32);
  \draw[nedge] (V3s) to[bend left=32] (V32);
  \draw[nedge] (V4s) -- (V41);
  \draw[nedge] (V41) -- (V42);
  \draw[nedge] (V4s) to[bend left=32] (V42);
  % row cliques [r] x {t}, t = 1, 2
  \draw[nedge] (V11) -- (V21);
  \draw[nedge] (V11) to[bend left=18] (V31);
  \draw[nedge] (V11) to[bend left=22] (V41);
  \draw[nedge] (V21) -- (V31);
  \draw[nedge] (V21) to[bend left=18] (V41);
  \draw[nedge] (V31) -- (V41);
  \draw[nedge] (V12) -- (V22);
  \draw[nedge] (V12) to[bend right=18] (V32);
  \draw[nedge] (V12) to[bend right=22] (V42);
  \draw[nedge] (V22) -- (V32);
  \draw[nedge] (V22) to[bend right=18] (V42);
  \draw[nedge] (V32) -- (V42);
  \node[zvtx, label={above:$z$}] (z) at (8.6,1.4) {};
  % the set C(z,x_1) = {z} u B_1
  \hl{V1s}\hl{V11}\hl{V12}\hl{z}
  \node[note] at (0.0,-1.0) {$B_1$};
  \node[note] at (2.2,-1.0) {$B_2$};
  \node[note] at (4.4,-1.0) {$B_3$};
  \node[note] at (6.6,-1.0) {$B_4$};
  \node[note, anchor=east] at (-0.7,2.8) {$0$};
  \node[note, anchor=east] at (-0.7,1.4) {$1$};
  \node[note, anchor=east] at (-0.7,0.0) {$2$};
\end{tikzpicture}}
\caption{The graph $K_1+H_{4,4}$, drawn through its complement: the dashed lines are the non-edges of $H_{4,4}$, the ringed vertices form the set $S$, and the highlighted set $\{z\}\cup B_1$ lies in every $4$-adjacency generator.}
\label{fig:counter}
\end{figure}

\begin{proof}
Put $m=k-2\ge2$; throughout the following claim $r\ge k$. We prove a slightly more general statement, which serves again for the polynomial construction below. Let $J$ and $I$ be sets with $|J|=r$ and $|I|=m$, let $S=J\times I$, and make two vertices of $S$ adjacent when they differ in both coordinates. For $u\in S$ let $R_u$ be the set of vertices of $S$ that agree with $u$ in at least one coordinate, that is, $u$ together with its non-neighbours in $S$; thus $|R_u|=r+m-1$. Let $\mathcal{L}$ be a family of subsets of $S$, each meeting every set $J\times\{c\}$ ($c\in I$) in exactly one vertex, whose union is $S$, and such that
\[
|L\symdiff L'|\ge k\quad\text{for distinct } L,L'\in\mathcal{L},\qquad\text{and}\qquad |L\cap R_u|\le m-1\quad\text{whenever } u\in S\setminus L.
\]
Let $H_{\mathcal{L}}$ be the graph obtained from $S$ by adding a clique of new vertices $x_L$ ($L\in\mathcal{L}$), each $x_L$ adjacent to the vertices of $S\setminus L$ and to no other vertex of $S$. We claim that $S$ is a $k$-adjacency generator of $H_{\mathcal{L}}$, that $K_1+H_{\mathcal{L}}$ has a $k$-adjacency generator, and that $\adim_k(K_1+H_{\mathcal{L}})=1+rm+|\mathcal{L}|$.

To count the vertices of $S$ in $C_{H_{\mathcal{L}}}(u,v)$, note that a vertex of $S$ other than $u$ and $v$ lies in this set if and only if it is adjacent to exactly one of $u$ and $v$, while $u$ and $v$ lie in it whenever they belong to $S$. For two clique vertices $x_L$ and $x_{L'}$, the vertices of $S$ in $C_{H_{\mathcal{L}}}(x_L,x_{L'})$ are those of $L\symdiff L'$, at least $k$ of them. For $u\in S$ and $x_L$, they are the vertices of $R_u\symdiff L$ together with $u$, and
\[
|R_u\symdiff L|=|R_u|+|L|-2|R_u\cap L|=(r+m-1)+m-2|R_u\cap L|.
\]
If $u\in L$, then $u\notin R_u\symdiff L$ and $|R_u\cap L|\le m$, which gives at least $r$ vertices; if $u\notin L$, then $u\in R_u\symdiff L$ and $|R_u\cap L|\le m-1$, which gives at least $r+1$. For two vertices $u,v\in S$ they are the vertices of $R_u\symdiff R_v$ together with $u$ and $v$. If $u$ and $v$ share their first coordinate $i$, then $R_u\cap R_v=\{i\}\times I$, and there are $2(r-1)+2=2r$ such vertices; if they share their second coordinate $c$, then $R_u\cap R_v=J\times\{c\}$, and there are $2(m-1)+2=2m$; otherwise $R_u\cap R_v$ consists of the two vertices that agree with $u$ in one coordinate and with $v$ in the other, and there are $2(r+m-1)-4=2(r+m-3)$, including $u$ and $v$. Since $r\ge k\ge4$ and $2m=2(k-2)\ge k$, every count is at least $k$, so $S$ is a $k$-adjacency generator of $H_{\mathcal{L}}$.

By the second identity of~\eqref{eq:joinC}, $C_{K_1+H_{\mathcal{L}}}(z,x_L)=\{z,x_L\}\cup L$ has exactly $m+2=k$ vertices, so it lies in every $k$-adjacency generator of $K_1+H_{\mathcal{L}}$; since the sets $L$ cover $S$, these sets cover the whole vertex set. The whole vertex set is indeed a $k$-adjacency generator: pairs of vertices of $H_{\mathcal{L}}$ are distinguished $k$ times by $S$, by the first identity; the pair $z,x_L$ by the $k$ vertices just named; and a pair $z,u$ with $u=(i,c)\in S$ by $z$ and the $r\ge k$ vertices of $J\times\{c\}$, none of which is adjacent to $u$. This proves the claim.

Now let $J=\{1,\dots,r\}$, $I=\{1,\dots,k-2\}$ and $L_i=\{i\}\times I=B_i\setminus\{x_i\}$, where $B_i=\{i\}\times\{0,1,\dots,k-2\}$ and $x_i=(i,0)$. By the definition of $H_{k,r}$, two vertices $(i,c)$ and $(j,c')$ with $c,c'\ge1$ are adjacent exactly when they differ in both coordinates, the vertices $x_1,\dots,x_r$ form a clique, and $x_i$ is adjacent to $(j,c')$ with $c'\ge1$ exactly when $j\ne i$, that is, when $(j,c')\notin L_i$. Thus $H_{k,r}=H_{\mathcal{L}}$ for $\mathcal{L}=\{L_1,\dots,L_r\}$ and $x_{L_i}=x_i$ (Figure~\ref{fig:counter} shows $H_{4,4}$ through its complement). This family satisfies the hypotheses: the sets $L_i$ partition $S$ and meet every set $J\times\{c\}$ once, $|L_i\symdiff L_j|=2(k-2)\ge k$ for $i\ne j$, and for $u=(j,c)$ with $j\ne i$ the set $L_i\cap R_u=\{(i,c)\}$ has $1\le m-1$ elements. By the claim, $\adim_k(H_{k,r})\le|S|=r(k-2)$ and $\adim_k(K_1+H_{k,r})=1+r(k-2)+r=r(k-1)+1$. The difference is at least $r+1\ge k+1$, and taking $r=k+\ell$ gives the last assertion.
\end{proof}

% fig_counter.tex -- Theorem thm:counter, k = r = 4. Node Vit = vertex (i,t), t in {s (= 0), 1, 2}.
% ALL DRAWN EDGES ARE EDGES OF THE COMPLEMENT of H_{4,4} (style nedge).

Observe that the argument fails for $r=k-1$, where $x_i$ and a vertex of $B_i\setminus\{x_i\}$ are distinguished by only $r=k-1$ vertices of $S$, and also for $k=3$, where $x_i$ and $x_j$ are distinguished by only $2(k-2)=2<3$ vertices of $S$, in agreement with the bound for $k\le3$. The same graphs show that the restriction $2a<k$ in the step bound is needed. For $H=H_{k,r}$ and $g(a)=\adim_k(H;a,0)$, the formula for $\dim_k(K_1+G)$ in Section~\ref{sec:joins} gives $1+g(k-1)\ge\adim_k(K_1+H)=r(k-1)+1$, with $g(k-1)$ finite, whereas $g(0)\le r(k-2)$; so the $k-1$ increments $g(a+1)-g(a)$, $0\le a\le k-2$, sum to at least $r$. Those with $2a<k$ are at most one each, and there are at most $k$ of them, so some increment with $2a\ge k$ is at least $(r-k)/(k-1)$, which is unbounded as $r$ grows.

\begin{figure}[ht]
\centering
\resizebox{0.34\linewidth}{!}{%
\begin{tikzpicture}[fig]
  \node[svtx] (G00) at (0.00,0.00) {};
  \node[svtx] (G01) at (0.00,0.75) {};
  \node[svtx] (G02) at (0.00,1.50) {};
  \node[svtx] (G03) at (0.00,2.25) {};
  \node[svtx] (G04) at (0.00,3.00) {};
  \node[svtx] (G05) at (0.00,3.75) {};
  \node[svtx] (G06) at (0.00,4.50) {};
  \node[svtx] (G10) at (1.20,0.00) {};
  \node[svtx] (G11) at (1.20,0.75) {};
  \node[svtx] (G12) at (1.20,1.50) {};
  \node[svtx] (G13) at (1.20,2.25) {};
  \node[svtx] (G14) at (1.20,3.00) {};
  \node[svtx] (G15) at (1.20,3.75) {};
  \node[svtx] (G16) at (1.20,4.50) {};
  \node[svtx] (G20) at (2.40,0.00) {};
  \node[svtx] (G21) at (2.40,0.75) {};
  \node[svtx] (G22) at (2.40,1.50) {};
  \node[svtx] (G23) at (2.40,2.25) {};
  \node[svtx] (G24) at (2.40,3.00) {};
  \node[svtx] (G25) at (2.40,3.75) {};
  \node[svtx] (G26) at (2.40,4.50) {};
  \node[svtx] (G30) at (3.60,0.00) {};
  \node[svtx] (G31) at (3.60,0.75) {};
  \node[svtx] (G32) at (3.60,1.50) {};
  \node[svtx] (G33) at (3.60,2.25) {};
  \node[svtx] (G34) at (3.60,3.00) {};
  \node[svtx] (G35) at (3.60,3.75) {};
  \node[svtx] (G36) at (3.60,4.50) {};
  % L_g: row y = 3 (g = 3)
  \begin{pgfonlayer}{blobs}\node[setB, fit=(G03)(G13)(G23)(G33), inner sep=6pt, label={[note]right:$L_g$}] {};\end{pgfonlayer}
  % L_f: the graph of f
  \begin{pgfonlayer}{halo}\draw[figorange!90!black, line width=0.9pt] (G01) -- (G13) -- (G25) -- (G30);\end{pgfonlayer}
  \hl{G01}\hl{G13}\hl{G25}\hl{G30}
  \node[mvtx, label={right:$x_f$}] (xf) at (5.9,3.10) {};
  \node[vtx, label={right:$x_g$}] (xg) at (5.9,2.25) {};
  \node[note] (xdots) at (5.9,1.50) {$\vdots$};
  \hl{xf}
  \begin{pgfonlayer}{blobs}\node[blob, fit=(xf)(xg)(xdots), inner sep=7pt, minimum width=1.5cm, label=below:$X$] (Xb) {};\end{pgfonlayer}
  \node[note] at (0.00,-0.6) {$0$};
  \node[note] at (1.20,-0.6) {$1$};
  \node[note] at (2.40,-0.6) {$2$};
  \node[note] at (3.60,-0.6) {$3$};
  \node[note, anchor=east] at (-0.45,0.00) {$0$};
  \node[note, anchor=east] at (-0.45,0.75) {$1$};
  \node[note, anchor=east] at (-0.45,1.50) {$2$};
  \node[note, anchor=east] at (-0.45,2.25) {$3$};
  \node[note, anchor=east] at (-0.45,3.00) {$4$};
  \node[note, anchor=east] at (-0.45,3.75) {$5$};
  \node[note, anchor=east] at (-0.45,4.50) {$6$};
\end{tikzpicture}}
\caption{The graph $F_{6,7}$, with the set $L_f$ for $f(j)=2j+1$ (highlighted) and the row $L_g$ of the constant polynomial $g=3$ (outlined). No edges are drawn; the line through $L_f$ only links its vertices.}
\label{fig:polyfamily}
\end{figure}
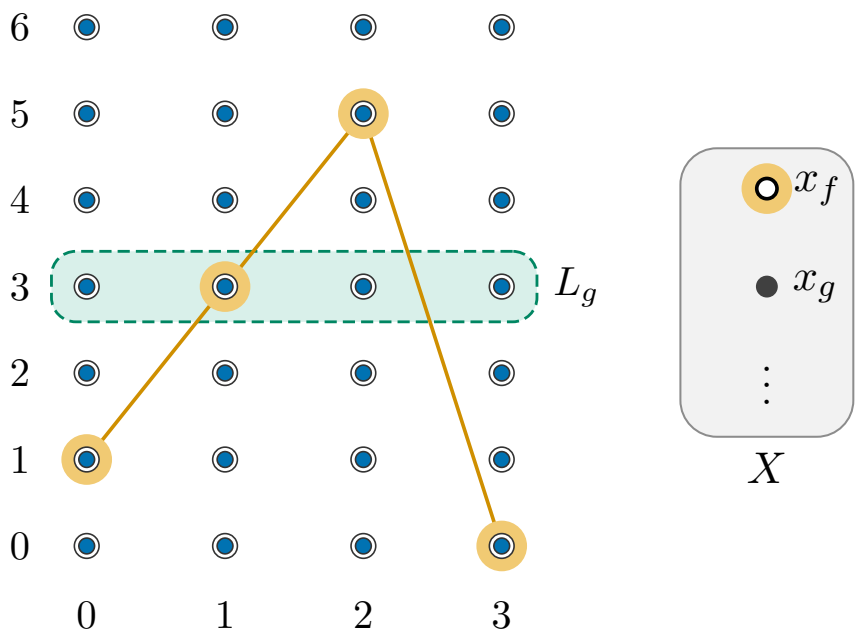

For $k\ge 6$, the excess can even grow superlinearly in $\adim_k(H)$. To measure this, for integers $k\ge1$ and $s\ge0$ let $E_k(s)$ denote the supremum of $\adim_k(K_1+H)-\adim_k(H)$ over all graphs $H$ with $\adim_k(H)\le s$ such that $K_1+H$ has a $k$-adjacency generator (when such graphs exist); it is at most $k$ for $k\le3$, as just shown, and the next theorem shows that it is finite for $k\ge4$ and determines its order of growth. Its upper bound is a packing: for the vertices outside a $k$-adjacency basis that have fewer than $k-1$ basis vertices outside their neighbourhoods, these sets of basis vertices pairwise meet in fewer than $q$ elements; its lower bound comes from Reed--Solomon codes, whose codewords meet in the same way (Figure~\ref{fig:polyfamily}).

\begin{theorem}\label{thm:growth}
Let $k\ge 4$ be an integer and put $q=\lfloor(k-2)/2\rfloor$.
\begin{enumerate}
\item[\textup{(a)}] For every graph $H$ such that $K_1+H$ has a $k$-adjacency generator, with $s=\adim_k(H)$,
\[
\adim_k(K_1+H) \le 1 + ks + (k-1)\biggl(1+\binom{s}{q}\biggr).
\]
\item[\textup{(b)}] For every prime $p\ge k$, there exists a graph $F_{k,p}$ on $(k-2)p+p^{q}$ vertices such that $K_1+F_{k,p}$ has a $k$-adjacency generator,
\[
\adim_k(F_{k,p}) \le (k-2)p, \qquad\text{and}\qquad \adim_k(K_1+F_{k,p}) = 1 + (k-2)p + p^{q}.
\]
\item[\textup{(c)}] With $c_k=(4(k-2))^{-q}$ and $C_k=3k-2$,
\[
c_k s^{q} \le E_k(s) \le C_k s^{q} \qquad\text{for all } s\ge 2(k-2)k.
\]
\end{enumerate}
\end{theorem}

\begin{proof}
\emph{Proof of~(a).} By the first identity of~\eqref{eq:joinC}, a $k$-adjacency generator of $K_1+H$ restricts to one of $H$, so $s=\adim_k(H)$ is finite. Let $S$ be a $k$-adjacency basis of $H$ and put $A_x=S\setminus N_H(x)$ for $x\in V(H)$. For distinct $x,y\in V(H)\setminus S$, a vertex of $S$ lies in $C_H(x,y)$ if and only if it is adjacent to exactly one of $x$ and $y$, so $S\cap C_H(x,y)=A_x\symdiff A_y$. Let $Y=\{x\in V(H):|A_x|\le k-2\}$. For distinct $x,y\in Y\setminus S$,
\[
k\le|A_x\symdiff A_y|=|A_x|+|A_y|-2|A_x\cap A_y|\le 2(k-2)-2|A_x\cap A_y|,
\]
so $|A_x\cap A_y|\le(k-4)/2$, that is, $|A_x\cap A_y|\le q-1$, and $A_x\ne A_y$. Thus $x\mapsto A_x$ is injective on $Y\setminus S$, and its image $\mathcal{F}$ is a family of subsets of $S$ whose distinct members meet in at most $q-1$ elements and have symmetric difference of size at least $k$. Two members with at most $q-1$ elements would have symmetric difference of size at most $2(q-1)\le k-4$, so at most one member has fewer than $q$ elements; every other member contains a $q$-element subset of $S$, and no such subset lies in two members. Hence $|Y\setminus S|\le1+\binom{s}{q}$ and $|Y|\le s+1+\binom{s}{q}$.

By the second identity, the existence of a $k$-adjacency generator of $K_1+H$ gives $|V(H)\setminus N_H(x)|\ge k-1$ for every $x\in V(H)$. Let $W$ consist of $z$, the vertices of $S$ and, for each $x\in Y$, some $k-1$ vertices of $V(H)\setminus N_H(x)$. Pairs of vertices of $H$ are distinguished $k$ times by $S$. For $x\notin Y$, the set $C_{K_1+H}(z,x)$ contains $z$ and the at least $k-1$ vertices of $A_x$, and for $x\in Y$ it contains $z$ and the $k-1$ vertices chosen for $x$. So $W$ is a $k$-adjacency generator of $K_1+H$, and
\[
\adim_k(K_1+H)\le|W|\le1+s+(k-1)|Y|\le1+ks+(k-1)\biggl(1+\binom{s}{q}\biggr).
\]

\emph{Proof of~(b).} Let $p\ge k$ be a prime, put $I=\{0,1,\dots,k-3\}\subseteq\F_p$ (these $k-2$ elements are distinct because $p>k-2$), and let $\mathcal{P}$ be the set of the $p^{q}$ polynomials over $\F_p$ of degree at most $q-1$. The graph $F_{k,p}$ has vertex set $S_0\cup X$, where $S_0=I\times\F_p$ (whose elements $(j,y)$ we view as lying in column $j$ and row $y$) and $X=\{x_f:f\in\mathcal{P}\}$; two vertices $(j,y)$ and $(j',y')$ of $S_0$ are adjacent if and only if $j\ne j'$ and $y\ne y'$, the set $X$ is a clique, and $x_f$ is adjacent to $(j,y)$ if and only if $y\ne f(j)$. Thus $x_f$ is adjacent to the vertices of $S_0$ outside $L_f=\{(j,f(j)):j\in I\}$, and $F_{k,p}$ is the graph $H_{\mathcal{L}}$ of the proof of Theorem~\ref{thm:counter} for $\mathcal{L}=\{L_f:f\in\mathcal{P}\}$, with $r=p\ge k$, $m=k-2$, $J=\F_p$ and the coordinates of $S_0$ interchanged, so that $L_f$ meets every column once. The hypotheses on $\mathcal{L}$ hold. The constant polynomials give all rows $I\times\{y\}$, so the sets $L_f$ cover $S_0$. Two distinct polynomials of $\mathcal{P}$ agree in at most $q-1$ points, so $|L_f\cap L_g|\le q-1$ and $|L_f\symdiff L_g|\ge2(k-2)-2(q-1)\ge k$, since $2(q-1)\le k-4$; in particular the $p^q$ sets $L_f$ are distinct. If $u=(j,y)\notin L_f$, then $f-y$ is a non-zero polynomial of degree at most $q-1$, so $L_f$ meets the row of $u$ in at most $q-1$ vertices and the column of $u$ in one, and $|L_f\cap R_u|\le q\le k-3=m-1$. The claim in that proof now shows that $K_1+F_{k,p}$ has a $k$-adjacency generator, $\adim_k(F_{k,p})\le|S_0|=(k-2)p$ and $\adim_k(K_1+F_{k,p})=1+(k-2)p+p^{q}$.

\emph{Proof of~(c).} Let $H$ be a graph with $s'=\adim_k(H)\le s$ such that $K_1+H$ has a $k$-adjacency generator. By part~(a), and since $s\ge1$, $q\ge1$ and $\binom{s'}{q}\le s^{q}$,
\[
\adim_k(K_1+H)-\adim_k(H)\le k+(k-1)s'+(k-1)\binom{s'}{q}\le(3k-2)s^{q}=C_ks^{q},
\]
so $E_k(s)\le C_ks^{q}$. For the lower bound, let $s\ge2(k-2)k$ and $\nu=\lfloor s/(2(k-2))\rfloor\ge k$. By Bertrand's postulate there is a prime $p$ with $\nu<p\le2\nu$, so that $p>k$, $(k-2)p\le2(k-2)\nu\le s$ and, $p$ being an integer, $p\ge\nu+1>s/(2(k-2))$. By part~(b), $F_{k,p}$ is one of the graphs over which $E_k(s)$ is taken, and
\[
E_k(s)\ge\adim_k(K_1+F_{k,p})-\adim_k(F_{k,p})\ge1+p^{q}>\biggl(\frac{s}{2(k-2)}\biggr)^{q}\ge c_ks^{q}.\qedhere
\]
\end{proof}

% fig_polyfamily.tex -- Theorem thm:growth (b), k = 6, p = 7 (a prime >= k), t = 1, J = {0,1,2,3}, f(j) = 2j+1 mod 7, g = 3.
% Node Gjy = vertex (j,y) of S_0. Edges inside S_0 and inside X are not drawn.

Since $q=\lfloor(k-2)/2\rfloor$, the theorem shows that $E_k(s)$ grows linearly in $s$ for $k\in\{4,5\}$, quadratically for $k\in\{6,7\}$, and in general as $s^{\lfloor(k-2)/2\rfloor}$ for $k\ge 4$, whereas $E_k(s)\le k$ for $k\le 3$. Both families are instances of one construction: with rows and columns interchanged and $r$ in place of $p$ (primality is not needed here), $H_{k,r}$ is the subgraph of the construction of $F_{k,p}$ induced by $S_0$ and the vertices of the constant polynomials. For $k\in\{4,5\}$ we have $q=1$, only constant polynomials occur, and $H_{k,p}$ is isomorphic to $F_{k,p}$.

\begin{remark}\label{rem:open}
Determining the exact value of $E_4(s)$ remains open. An exhaustive computer search over all graphs with at most ten vertices (generated up to isomorphism by \texttt{geng} of \textsc{nauty}~\cite{McKay14nauty}, $12{,}005{,}168$ graphs of order ten), in which both $\adim_4(H)$ and $\adim_4(K_1+H)$ were computed by exhaustive search over vertex subsets, shows that $\adim_4(K_1+H)\le\adim_4(H)+3$ for every such graph whose join with $K_1$ has a $4$-adjacency generator, with equality first attained at order nine, so together with the $12$-vertex graph $H_{4,4}$ this implies that the least order of a counterexample at $k=4$ is $11$ or $12$; whether an $11$-vertex counterexample exists remains open. For $k\in\{4,5\}$, where $E_k(s)$ grows linearly in $s$ and Theorem~\ref{thm:counter} yields $\adim_k(K_1+H_{k,r})\ge\frac{k-1}{k-2}\adim_k(H_{k,r})+1$, whether there exists a constant $d_k$ such that $\adim_k(K_1+H)\le\frac{k-1}{k-2}\adim_k(H)+d_k$ for every graph $H$ whose join with $K_1$ has a $k$-adjacency generator also remains open (for $k\ge 6$, no linear bound holds by Theorem~\ref{thm:growth}).
\end{remark}

\section{A computational comparison}\label{sec:experiments}

To measure what the structure of a graph is worth, we compared an implementation of Algorithm~\ref{alg:table} with two exact solvers and two heuristics, which treat a graph as a system of constraints on pairs of vertices, on synthetic random graphs with up to $6400$ vertices, assembled by joins, disjoint unions and lexicographic products, recording the running time, the share of values proved optimal and, for the heuristics, the distance from the optimum.

\subsection*{Instances}
The graphs are lexicographic products $Q\circ(H_1,\dots,H_r)$ with random quotients $Q$ whose factors are built in the same way. In the \emph{cographs} the quotients alternate between complete and edgeless graphs with two to four vertices, starting from a complete graph at the root. In the \emph{twin-free graphs} every quotient is a random prime graph with four to six vertices, drawn with edge probability $1/2$ until it is prime, and every factor is again such a graph or a single vertex, so that the graph has no twins and modular width at most six. The \emph{mixed graphs} have a prime root and alternate between prime quotients with four to six vertices and complete or edgeless quotients with two or three vertices. In the cographs and the mixed graphs the sizes of the factors form a uniformly random composition of the number of vertices, and in the mixed graphs a factor with fewer than four vertices that would receive a prime quotient receives an edgeless one. In the twin-free graphs the number of children is chosen uniformly among the feasible ones, and the sizes of the factors are proposed as uniformly random compositions and accepted when every part can be realised (a single vertex or at least four vertices); after $200$ rejected proposals a composition is built at random part by part. The vertices are finally relabelled at random, so that the algorithm has to recover the decomposition. For each family, each $n\in\{25,50,100,\dots,6400\}$ (obtained by doubling) and five seeds we drew one graph, $135$ graphs in all, and asked for $\dim_k$ with $k\in\{1,2,3\}$. Every cograph and mixed graph drawn has twins, which are distinguished only by themselves, so it has no $3$-metric generator; this leaves $315$ pairs of a graph and a value of $k$ with a finite answer.

\subsection*{Methods}
Our implementation, written in Python, computes the modular decomposition top-down, through the connected components of the graph and of its complement and, at prime nodes, the maximal modules found by partition refinement; this is simpler than the linear-time algorithm of~\cite{MS99}, and on the largest graphs it takes most of the running time. At a prime node, the enumeration of the reduced program keeps for each child only the pairs $(a,b)$ that are coordinatewise maximal among those with the same finite entry of its table. This loses nothing, because that entry is both the cost and the size $s_v$ of the child, while the left-hand sides of the constraints are non-decreasing in the margins.

The four other methods work with the defining inequalities $|S\cap D_\Gamma(u,v)|\ge k$, which as an integer linear program read
\[
  \min\sum_{w\in V(\Gamma)}x_w\quad\text{subject to}\quad\sum_{w\in D_\Gamma(u,v)}x_w\ge k\ \text{ for all distinct }u,v,\qquad x\in\{0,1\}^{V(\Gamma)},
\]
as in the integer programming approach of Klav\v{z}ar, Rahbarnia and Tavakoli~\cite{Klavzar21binary}. Identical constraints were merged before any of these methods was run; merging leaves the feasible sets and the optima unchanged; for the heuristics it changes the vertex scores. At $n=800$ between $182{,}469$ and $319{,}425$ distinct constraints remain. The program was solved exactly by the HiGHS solver of Huangfu and Hall~\cite{HuangfuHall18}, called through SciPy~1.17~\cite{Virtanen20scipy}, whose interface passes the constraints to HiGHS in floating point, so that a leaner interface might need less memory, and by the CP-SAT solver of OR-Tools~\cite{PerronDidierCPSAT} with a single worker. The greedy heuristic adds, one at a time, the vertex that lies in the most constraints still short of $k$ and then discards, in reverse order, every vertex whose removal keeps the set a $k$-metric generator. The genetic algorithm follows Kratica, Kova\v{c}evi\'c-Vuj\v{c}i\'c and \v{C}angalovi\'c~\cite{Kratica09genetic}, adapted to $k$: a population of $50$ binary strings, tournament selection, uniform crossover and mutation, with every offspring completed greedily to a $k$-metric generator and then reduced in random order.

All methods ran on one laptop (Intel Core Ultra~7 155H), up to ten runs at a time, each on one thread and with at most $14$~GB of memory, except that SciPy runs HiGHS with additional threads (in a run we measured $1.7$ seconds of processor time per second). The exact solvers had $300$ seconds for each value of $k$, and the genetic algorithm stopped after $300$ generations or once $60$ seconds had passed; it builds its initial population before it first checks the clock, and checks it again only at the end of each generation. The four other methods were run up to $n=800$, and our algorithm for every $n$. The reported times include the construction of the constraints, and for CP-SAT of its model (more than a minute at $n=800$), and for our algorithm the modular decomposition, computed once per graph and counted in full for each value of $k$.

Beforehand, the implementation was compared with exhaustive search over vertex subsets, entry by entry of the $k$-adjacency table for $k\le4$ on all $1{,}252$ graphs with at most seven vertices and on $126$ generated graphs with eight to fourteen vertices, and value by value of $\dim_k$ on the connected ones, with no difference; deliberately corrupted versions of it were detected. In the comparison itself, all $333$ optimal values proved by HiGHS or CP-SAT equal the values returned by our algorithm, and every run of CP-SAT stopped by the time limit returned a $k$-metric generator at least as large and a lower bound at most as large as that value.

\subsection*{Results}
\begin{figure}[ht]
\centering
\includegraphics[width=3.45in]{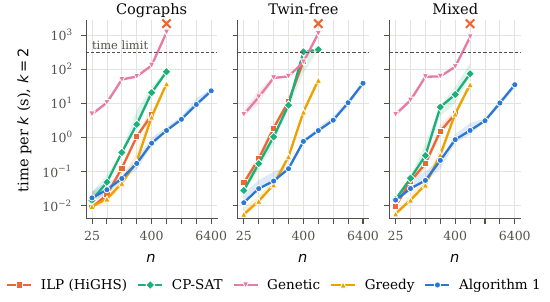}
\caption{Median running time per value of $k$ against the number of vertices $n$ for $k=2$, with the range over five seeds shaded. A cross on the upper edge marks a size at which every run of a method exceeded the memory limit; the dashed line is the time limit of the exact solvers, to which the time to build the model is added.}
\label{fig:runtime}
\end{figure}

Our algorithm returned the exact value for all $315$ pairs, in at most $44.6$ seconds per value of $k$, on graphs with up to $6400$ vertices and $16.8$ million edges; at $n=6400$ the median time per value of $k$ was $23.0$, $38.8$ and $34.9$ seconds on the cographs, the twin-free graphs and the mixed graphs, $93\%$ of it for the modular decomposition. At $n=800$ (Figure~\ref{fig:runtime}) its median time lies between $1.60$ and $1.64$ seconds over the seven combinations of a family and a value of $k$ with a finite answer ($k=1,2$ for the cographs and the mixed graphs, $k=1,2,3$ for the twin-free graphs), whereas the median time of CP-SAT lies between $73.6$ and $379.2$ seconds, and HiGHS exceeded $14$~GB of memory on all $15$ graphs of that size before reaching a solution.

\begin{figure}[ht]
\centering
\includegraphics[width=3.45in]{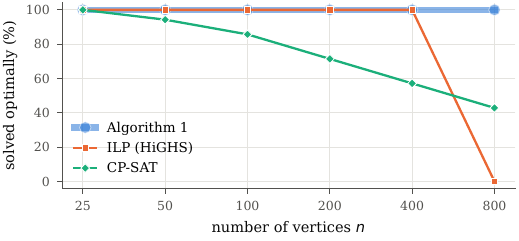}
\caption{Share of the pairs of a graph and a value of $k\in\{1,2,3\}$ solved to proven optimality, over all three families.}
\label{fig:solved}
\end{figure}

Up to $n=400$, HiGHS proved the optimum for all $35$ pairs of each size, while the share proved by CP-SAT fell from $100\%$ at $n=25$ to $57.1\%$ at $n=400$ and $42.9\%$ at $n=800$, that is, $15$ of the $35$ pairs of that size (Figure~\ref{fig:solved}); $30$ of its $52$ runs stopped by the time limit were on twin-free graphs. At $n=800$, our algorithm used at most $78$~MB of memory, compared with up to $12.3$~GB for CP-SAT.

\begin{figure}[ht]
\centering
\includegraphics[width=3.45in]{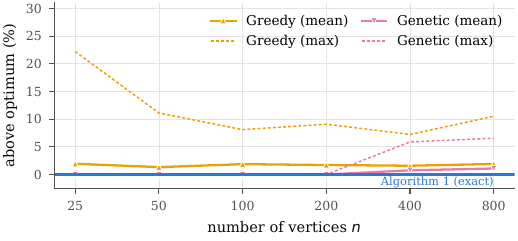}
\caption{Excess of the heuristics over the optimum given by Algorithm~\ref{alg:table}, in per cent: the mean (solid) and the maximum (dashed) over all families and all $k$.}
\label{fig:quality}
\end{figure}

The exact values also measure the heuristics (Figure~\ref{fig:quality}). Over the $210$ runs of each heuristic, the greedy heuristic found the optimum $105$ times and was on average $1.7\%$ above it, at most $22.2\%$, and at $n=800$ up to $32$ vertices above it. The genetic algorithm found the optimum $180$ times and was on average $0.3\%$ above it, at most $6.6\%$; however, for $n\ge400$ it completed at most one generation within its budget, so that its result there is essentially the best of its initial population of $50$ completed random sets, and at $n=800$ its median time for $k=2$ was $1112$ seconds. Of the $52$ runs of CP-SAT stopped by the time limit, $28$ had in fact found an optimal set without proving it.

On graphs with at most $100$ vertices the greedy heuristic, which carries no guarantee, is faster than our algorithm by a factor below three in the medians for $k=2$, and the medians of all methods other than the genetic algorithm stay below two seconds, so that small instances gain little from the structure. More importantly, the advantage rests on the bounded modular width of these families: the bound on its running time in Remark~\ref{rem:algorithm} grows as $(k+1)^{2\operatorname{mw}(\Gamma)}$, so that on a graph with a large prime node, a prime graph in particular, no advantage can be expected from the algorithm, and one has to rely on general methods there.

\begin{figure}[ht]
\centering
\includegraphics[width=3.45in]{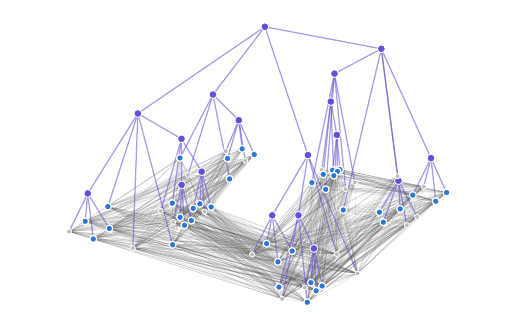}
\caption{A twin-free graph with $60$ vertices (bottom plane) and its modular decomposition tree above it, whose internal nodes are prime; the $39$ vertices of a $2$-metric basis are drawn in blue.}
\label{fig:render}
\end{figure}

Figure~\ref{fig:render} shows the structure that the algorithm exploits, on a twin-free graph with $60$ vertices and $893$ edges drawn by the same random procedure with prime quotients of at most five vertices; the algorithm gives $\dim_2=39$, and the $2$-metric basis drawn is an optimal solution of the integer program, checked to be a $2$-metric generator of that size.

\section{Concluding remarks}\label{sec:concl}

The $k$-adjacency tables of the factors determine the $k$-metric dimension of joins and of lexicographic products over connected base graphs of order at least two, for every $k$, trivial or disconnected factors included. Since the table of a lexicographic product is determined by these data, it can be computed along the modular decomposition, in polynomial time for fixed $k$ and bounded modular width. On random graphs with up to $6400$ vertices of modular width at most six, this computation returned all $315$ finite values for $k\le3$ within $45$ seconds, whereas at $800$ vertices two integer programming solvers, with $300$ seconds and $14$~GB per value, proved fewer than half of them. The conjectured bound for joins with a single vertex~\cite{ERR16} holds for $k\le3$ and fails for every $k\ge4$; there, over graphs $H$ with $\adim_k(H)\le s$ whose join with a vertex has a $k$-adjacency generator, the largest excess $E_k(s)$ lies between two positive constant multiples of $s^{\lfloor(k-2)/2\rfloor}$ for $s\ge2(k-2)k$.

\subsection*{Open questions}

Remark~\ref{rem:open} collects the open questions on joins with a single vertex: the exact value of $E_4(s)$, the least order of a counterexample at $k=4$, and a linear bound with slope $\frac{k-1}{k-2}$ for $k\in\{4,5\}$; the leading constant of $E_k(s)$ is unknown. Whether other operations admit such a table for every $k$, for instance rooted products~\cite{Prabhu26computing}, variants of the corona product~\cite{EYR16cor}, or the hierarchical, splice and link products~\cite{Klavzar21binary}, remains open. Finally, it remains open whether the factor $(k+1)^{2\operatorname{mw}(\Gamma)}$ in the running time of Remark~\ref{rem:algorithm} can be reduced, for instance for restricted classes of prime quotients.

\section*{Supplementary material}
The supplementary material consists of Python notebooks, with their outputs, that recompute, from the definitions and by exhaustive search over vertex subsets, the following values obtained by computer: the tables of Example~\ref{ex:tables}; the tables and the two dimensions of Remark~\ref{rem:thesis}, together with the properties $\mathcal{P}_3$ to $\mathcal{P}_6$ of the graph used there; the values of Example~\ref{ex:p4trivial}; the tables and the two values of Remark~\ref{rem:notclosed}; and the exhaustive search of Remark~\ref{rem:open} over all graphs with at most ten vertices. It also contains the code, the configuration with the seeds, and the results of the comparison of Section~\ref{sec:experiments}.

\section*{Declaration of generative AI in the writing process}
During the preparation of this work the author used Claude (Anthropic) for language refinement,
technical editing, computational verification of examples, and symbolic computations.
The authors reviewed and edited the content and takes full responsibility for it.

%\section*{Declarations}
%
%\noindent\textbf{Ethical Approval}\\
%Not applicable.\\[2mm]

%\noindent \textbf{Competing interests}\\
%The authors declare that they do not have any conflict of interest regarding this manuscript.\\[2mm]
%%
%\noindent \textbf{Authors' contributions}\\
%All authors contributed equally to this work. \\[2mm]
%%
%\noindent \textbf{Funding}\\
%Sakander Hayat is supported by UBD Faculty Research Grants under Grant Number\\
% UBD/RSCH/1.4/FICBF(b)/2022/053.\\[2mm]

%
%\noindent \textbf{Availability of Data and Materials}\\
%The supplementary material consists of Python notebooks, with their outputs, that recompute, from the definitions and by exhaustive search over vertex subsets, the following values obtained by computer: the tables of Example~\ref{ex:tables}; the tables and the two dimensions of Remark~\ref{rem:thesis}, together with the properties $\mathcal{P}_3$ to $\mathcal{P}_6$ of the graph used there; the values of Example~\ref{ex:p4trivial}; the tables and the two values of Remark~\ref{rem:notclosed}; and the exhaustive search of Remark~\ref{rem:open} over all graphs with at most ten vertices. It also contains the code, the configuration with the seeds, and the results of the comparison of Section~\ref{sec:experiments}. %\\[2mm]

%\noindent \textbf{Acknowledgments}\\
%The authors are indebted to the anonymous reviewers' for suggesting improvements to the initial submission of the paper.

%\newpage
%\bibliographystyle{unsrt}
%\bibliography{bibfile.bib}

%\section*{References}

\end{document}